\documentclass[a4paper,11pt,twoside,leqno]{article}
\usepackage{amsmath,amssymb,amsfonts,amsthm,graphicx,fancyhdr}
\usepackage[utf8]{inputenc}
\usepackage[T1]{fontenc}
\usepackage[colorlinks=true]{hyperref}
\usepackage{mathtools}
\usepackage{thmtools}

\newtheorem{teo}{Theorem}[section]
\newtheorem{lem}[teo]{Lemma}
\newtheorem{prop}[teo]{Proposition}
\newtheorem{cor}[teo]{Corollary}
\newtheorem{dfn}[teo]{Definition}

\newtheorem{teoA}{Theorem}

\declaretheoremstyle[
  spaceabove=\topsep, spacebelow=\topsep,
  headfont=\bf,
  notefont=\mdseries, notebraces={(}{)},
  bodyfont=\rmfamily,
  postheadspace=1em,
  qed=$\Diamond$
]{drem}
\declaretheorem[style=drem, name=Remark, numberlike=teo]{rmk}
\declaretheorem[style=drem, name=Example, numberlike=teo]{exa}

\newcommand{\eg}[0]{\emph{e.g.} }
\newcommand{\ie}[0]{\emph{i.e.} }
\newcommand{\ssl}[1]{\underline{#1}}
\newcommand{\srl}[1]{\overline{#1}}
\newcommand{\mr}[1]{\mathrm{#1}}
\newcommand{\mb}[1]{\mathbf{#1}}
\newcommand{\mc}[1]{\mathcal{#1}}
\newcommand{\ms}[1]{\mathsf{#1}}
\newcommand{\pgen}[1]{\langle #1 \rangle}

\newcommand{\eps}[0]{\varepsilon}
\newcommand{\rr}[0]{\ensuremath{\mathbb{R}}}
\newcommand{\zz}[0]{\ensuremath{\mathbb{Z}}}

\newcommand{\ee}[0]{\ensuremath{\mathbb{E}}}

\newcommand{\del}[0]{\partial}
\newcommand{\Id}[0]{\mathrm{Id}}
\newcommand{\img}[0]{\mathrm{Im}\,}
\newcommand{\un}[0]{\mathbf{1}}
\newcommand{\vide}[0]{\varnothing}

\newcommand{\comp}[0]{\mathsf{c}}
\newcommand{\cay}[0]{\mathrm{Cay}}
\newcommand{\Gm}{\Gamma}
\newcommand{\gm}{\gamma}
\newcommand{\lmd}{\lambda}
\newcommand{\TC}[0]{\mr{TC}}
\newcommand{\W}[0]{\ms{W}}
\newcommand{\D}[0]{\ms{D}}
\newcommand{\HD}[0]{\ms{HD}}
\newcommand{\cP}[0]{\mc{P}}
\newcommand{\dd}[0]{\mathrm{d}}
\newcommand{\lph}[0]{\ssl{\ell^pH}^1}
\newcommand{\ex}[0]{\mr{ex}}

\begin{document}

\begin{center}
\Large Transport problems and reduced $\ell^p$-cohomology\\ in degree one
\vspace*{1cm}

\centerline{\large Antoine Gournay\footnote{The author gratefully acknowledges partial support from the ERC AdG grant 101097307.}}
\end{center}

\vspace*{.6cm}

\centerline{\textsc{Abstract}}

\begin{center}
\parbox{13cm}{{ \small
Amenability of a group can be interpreted as a transport problem (a criterion due to F{\o}lner which has recently been revisited by Cannon, Floyd \& Parry). A short proof of this is presented here, together with an extension to $\ell^p$-variants: the $\ell^q$-cost of evacuating a finite set, where $q = p/(p-1)$, is the inverse of an $\ell^p/\ell^1$-isoperimetric ratio (F{\o}lner's criterion corresponds to $p=1$).
These techniques are then used to study the reduced $\ell^p$-cohomology in degree one of graphs and groups through transport problems in which the cost of a flow is its $\ell^q$-norm.
The cohomology vanishes exactly when transport through ``infinity'' is never cheaper.
This is done by a duality between the transport metric and the Sobolev norms.
Furthermore, a converse of a previous vanishing result is proved: on a group which is not virtually nilpotent, the cohomology vanishes if and only if the $\ell^q$-cost between the distributions at time $n$ of random walks started at neighbouring points tends to $0$.
For $p=2$ it is shown that the limit of these transport costs is given by free and wired effective resistances, and hence related to the first $\ell^2$-Betti number.
}}
\end{center}

\section{Introduction}\label{s-intro}

Amenability of a group can be interpreted as a transport problem. By a criterion of F{\o}lner \cite{Fol55}, revisited by Cannon, Floyd \& Parry \cite{CFP}, a finitely generated group is non-amenable if and only if every finite set of vertices of a Cayley graph can be evacuated by a transport pattern which carries a bounded amount of mass through each edge (Theorem \ref{tfolner}). Here a transport pattern is a function $\tau$ on the edges whose divergence $\nabla^*\tau$ is the difference of two mass distributions, and an \emph{evacuation plan} of a finite set $F$ is a finitely supported $\tau$ with $\nabla^*\tau = \un_F - \xi$, for some $\xi \geq 0$ supported outside $F$. The first result is a short proof of this criterion, together with an extension to $\ell^p$-variants, in which the cost of a transport pattern is its $\ell^q$-norm.

\begin{teoA}\label{tA}
Let $\Gm = (X,E)$ be an infinite connected graph of bounded valency, $F \subset X$ a non-empty finite set, $p \in [1,\infty]$ and $q = p/(p-1)$. Then
\[
\min_{\mathrm{supp} f \subset F,\ f \neq 0} \frac{\|\nabla f\|_{\ell^p(E)}}{\|f\|_{\ell^1(X)}}
= \Big( \min \big\{ \|\tau\|_{\ell^q(E)} \;\big|\; \tau \text{ is an evacuation plan of } F \big\} \Big)^{-1}.
\]
If $1<p<\infty$, the second minimum is attained at $\tau = |\nabla g|^{p-2}\nabla g$, where $g$ is the $p$-torsion function of $F$, \ie $\nabla^*\big(|\nabla g|^{p-2}\nabla g\big) = 1$ on $F$ and $g = 0$ outside $F$; then $\|\tau\|_{\ell^q(E)}^q = \sum_{x \in F} g(x)$.
\end{teoA}
Theorem \ref{tA} is proved in \S{}\ref{s-transp} (Theorem \ref{tfollp} and Remark \ref{rmk-ptorsion}). For $p=1$ the left-hand side is $\min_{\vide \neq F' \subseteq F} 2|\del F'|/|F'|$, so Theorem \ref{tA} contains F{\o}lner's criterion (Theorem \ref{tfolner}), with a proof which does not use Farkas' lemma. For $p=2$, $g$ is given by expected exit times of a random walk (Remark \ref{rmk-N2exit}).

These techniques are then used to study the reduced $\ell^p$-cohomology in degree one. Let $1<p<\infty$ and $q = p/(p-1)$. For a graph $\Gm = (X,E)$ of bounded valency, it is $\lph(X) := \nabla \D^p(X) / \srl{\nabla \ell^p(X)}$, where $\D^p(X)$ is the space of functions whose gradient is in $\ell^p(E)$ (\S{}\ref{ss-graphs}, and \cite{Go-frontier} for a survey); for a finitely generated group $G$, $\lph(G)$ is that of a Cayley graph. It vanishes, for instance, if $G$ has an infinite FC-centre (Kappos \cite[Theorem 6.4]{Kap}, \cite[Theorem 3.2]{Go-trans}), if $G$ is amenable and $p \leq 2$ (Cheeger \& Gromov \cite{CG} for $p=2$, and \cite{Go15}), or if $G$ is Liouville for some symmetric, finitely supported, generating measure \cite[Theorem 1.2 and Corollary 3.14]{Go15}. Whether it vanishes for every amenable group is a question which goes back at least to Gromov \cite[\S{}8.$A_1$.($A_2$), p.~226]{Gro93}; see also Tessera \cite{Tes09}.

For $\mu,\xi \in \ell^1(X)$, the $\ell^q$-transport cost $\W^q(\mu,\xi)$ is the infimum of $\|\tau\|_{\ell^q(E)}$ over the $\tau$ with $\nabla^*\tau = \xi - \mu$ which are limits of finitely supported functions for the norm $\|\tau\|_{\ell^q(E)} + \|\nabla^*\tau\|_{\ell^1(X)}$. It is the norm of $\xi-\mu$ dual to the $\ell^p$-norm of the gradient of bounded functions (Theorem \ref{tlpdual}), \ie a discrete negative Sobolev norm, and this duality is the main tool. Allowing all $\tau \in \ell^q(E)$ gives a cost $\W^q_0 \leq \W^q$, for which mass may also be sent to infinity and brought back (Example \ref{exalp}). The cohomology vanishes exactly when transport through infinity is never cheaper:

\begin{teoA}\label{tB}
Let $\Gm = (X,E)$ be an infinite connected graph of bounded valency. Then $\lph(X) = \{0\}$ if and only if $\W^q_0(\mu,\xi) = \W^q(\mu,\xi)$ for all finitely supported $\mu,\xi$ with the same total mass. If $\lph(X) = \{0\}$, the equality holds for all $\mu,\xi \in \ell^1(X)$ of equal mass.
\end{teoA}
This is Proposition \ref{plpcohom}(c),(d).

Let now $G$ be an infinite finitely generated group, $S$ a finite symmetric generating set, and $P$ a symmetric, finitely supported probability measure whose support generates $G$, so that $P^n$ and $\lmd_sP^n$ are the distributions at time $n$ of the random walks started at $e$ and at $s$. Let
\[
\W^q_s(n) := \W^q(P^n, \lmd_sP^n) \quad (s \in S,\ n \geq 0)
\qquad \text{and} \qquad
\rho^q(n) := \sum_{k \geq n}\W^q(P^k,P^{k+1}),
\]
the transport costs being computed in the Cayley graph $\cay(G,S)$.
The first quantity is a ``lateral'' transport cost for the distribution at time $n$, while the second is, via the triangle inequality, an upper bound for the transport cost of the random walk to ``infinity''.

\begin{teoA}\label{tC}
Let $G$ be an infinite finitely generated group which is not virtually nilpotent, or is virtually nilpotent of growth degree $d > 2p$. Then $\rho^q(0) < \infty$ and, for every $s \in S$:
\begin{enumerate}
\item[(a)] the limit $\W^q_s(\infty) := \lim_n \W^q_s(n)$ exists, and $|\W^q_s(n) - \W^q_s(\infty)| \leq 2\rho^q(n)$ for all $n$;
\item[(b)] $\lph(G) = \{0\}$ if and only if $\W^q_s(\infty) = 0$ for every $s \in S$;
\item[(c)] every $u \in \D^p(G)$ has a boundary value $\tilde u := \lim_n \cP^n u$, where $\cP$ is the Markov operator of $P$, and $\W^q_s(\infty) = \sup\big\{ |\tilde u(s) - \tilde u(e)| \;:\; \|\nabla u\|_{\ell^p(E)} \leq 1\big\}$.
\end{enumerate}
\end{teoA}
The vanishing of $\lph(G)$ when $\W^q_s(\infty) = 0$ for every $s$ is the boundary value argument of \cite[\S{}3]{Go15} (see also \cite[Theorem 1.3]{Go-trans} and Remark \ref{rtc}); the new part of Theorem \ref{tC}(b) is the converse. Theorem \ref{tC} remains true with $P^n$ and $\lmd_sP^n$ replaced by the exit distributions from large balls or F{\o}lner sets (Remark \ref{rexit}), and $\W^q_s(n) \to 0$ on virtually nilpotent groups (Remark \ref{rvn}). Boundedness of $\W^q_s(n)$ carries no information; the right substitute is ``bounded, with patterns tending pointwise to $0$'' (Remark \ref{rbounded}), as in \cite[\S{}4]{Go22}. For $p=2$ and the simple random walk, $\W^2_s(n)^2$ decreases to half the difference of the free and wired effective resistances between $e$ and $s$, and $\sum_{s}\W^2_s(n)^2 = \beta^{(2)}_1(G) + P^{2n}(e)$ (Proposition \ref{presist}, Remark \ref{rresist}). Since $q \mapsto \W^q$ is non-increasing, Gromov's question is whether $\W^q_s(n) \to 0$ for amenable groups and $1<q<2$.

\textit{Acknowledgements:} Claude Opus 5.6 (Anthropic) was used to assist in drafting parts of this manuscript. The content was reviewed and substantially revised by the author, who is responsible for the final text.

\section{Preliminaries}\label{s-prelim}

\subsection{Graphs and function spaces}\label{ss-graphs}
A graph $\Gm = (X,E)$ has a set of vertices $X$ and a symmetric set of oriented edges $E \subseteq X \times X$; we write $x \sim y$ if $(x,y) \in E$. All graphs have bounded valency. Functions on $E$ are anti-symmetric: $\tau(y,x) = -\tau(x,y)$. The pairings are $\pgen{f \mid g} = \pgen{f \mid g}_X := \sum_{x} f(x)g(x)$ and $\pgen{\tau \mid \tau'} = \pgen{\tau \mid \tau'}_E := \sum_{(x,y) \in E}\tau(x,y)\tau'(x,y)$, and $\|\tau\|_{\ell^r(E)}^r := \sum_{(x,y)\in E}|\tau(x,y)|^r$, so that both orientations of an edge are counted. With these conventions $\pgen{\cdot \mid \cdot}_E$ identifies the dual of $\ell^p(E)$ isometrically with $\ell^q(E)$, for $1 \leq p < \infty$ and $q = p/(p-1)$.
It is important to note that anti-symmetric functions are complemented in the space of all $\ell^p$-functions on $E$ (the anti-symmetrisation $\tau \mapsto \frac12(\tau - \check\tau)$, where $\check\tau(x,y) := \tau(y,x)$, is a projection of norm $1$), so that there are no complications due to the restriction to a subspace.

The gradient of $f : X \to \rr$ is the function $\nabla f(x,y) := f(y) - f(x)$ on the edges, and the divergence of $\tau:E \to \rr$ is
\[
\nabla^*\tau(x) := \sum_{y \sim x}\tau(y,x) - \sum_{y \sim x}\tau(x,y) = 2\sum_{y\sim x}\tau(y,x),
\qquad \text{so that} \qquad \pgen{\tau \mid \nabla f}_E = \pgen{\nabla^*\tau \mid f}_X
\]
whenever $\tau$ or $f$ is finitely supported. If $\Gm$ is $D$-regular, then $\nabla^*\nabla = 2D(\Id - \cP)$, where $\cP f(x) := \frac1D\sum_{y\sim x}f(y)$ is the Markov operator of the simple random walk. We write $\ell^0(X)$ and $\ell^0(E)$ for the spaces of finitely supported functions. The $\sigma \in \ell^0(E)$ with $\nabla^*\sigma = 0$, called cycles, are the finite linear combinations of path functions (\S{}\ref{s-transp}) of closed paths.

\subsection{Groups and random walks}\label{ss-rw}
In \S{}\ref{s-rw}, $G$ is an infinite finitely generated group, $S=S^{-1}$ a finite generating set not containing $e$, $|\cdot|$ the word length and $\Gm = \cay(G,S)$ the Cayley graph whose edges are the pairs $(x,xs)$ with $x \in G$ and $s \in S$; its distance is $d(x,y) = |x^{-1}y|$, and $B_r := \{x : |x| \leq r\}$ are the balls centred at the identity element. Left translations $\lmd_\gm\xi(x) := \xi(\gm^{-1}x)$ act on $\Gm$ by graph automorphisms.

$P$ is a symmetric probability measure on $G$ with finite support generating $G$; $r_P := \max\{|g| : P(g)>0\}$ is the radius of its support and $L_P := \sum_g P(g)|g|$ denotes its first moment. Let $\sigma_1, \sigma_2, \ldots$ be independent with law $P$ and $X_n := \sigma_1 \cdots \sigma_n$, so that the convolution power $P^n$ is the law of $X_n$ and $\lmd_xP^n$ is the law of $xX_n$, \ie the distribution at time $n$ of the random walk started at $x$. The simple random walk is $P = |S|^{-1}\sum_{s \in S}\delta_s$. The Markov operator is
\[
\cP u(x) := \sum_g P(g)\,u(xg), \qquad \text{so that} \qquad \cP^n u(x) = \ee\, u(xX_n) = \pgen{ u \mid \lmd_xP^n },
\]
and $u$ is \emph{$P$-harmonic} if $\cP u = u$. For the simple random walk, $\cP$ is the operator of \S\ref{ss-graphs} and $\nabla^*\nabla = 2|S|(\Id - \cP)$.

\section{Amenability as a transport problem}\label{s-transp}

This section is about a criterion of F{\o}lner \cite{Fol55} (Theorem \ref{tfolner} below), characterising non-amenability in terms of transport, which was put in a friendly language for the modern reader (and sharpened) by Cannon, Floyd \& Parry \cite{CFP}.
The aim is to reprove it while avoiding the reference to Farkas' lemma in the proof given in \cite{CFP}, and, more importantly, to generalise it to norms other than $\ell^\infty$. (The Hahn--Banach theorem is slightly stronger than Farkas' lemma in finite dimension, but to the author's mind the former is conceptually clearer.)

Throughout this section $\Gamma = (X,E)$ is an infinite connected graph of bounded valency (with the conventions of \S{}\ref{ss-graphs}).
A {\bfseries transport pattern} is a finitely supported function on the edges $\tau:E \to \rr$.
Note that for any finitely supported function $\tau$, $\nabla^* \tau = \xi - \mu$ where $\mu$ and $\xi$ are positive and $\| \mu\|_{\ell^1} = \| \xi \|_{\ell^1}$ (since $\sum_{x \in X} \nabla^*\tau(x) =0$).
As such $\tau$ can be seen as the instructions to transport the mass distribution $\mu$ to the mass distribution $\xi$.
Cannon, Floyd \& Parry use the term cooling function when $\mu$ is the characteristic function of a set (and $\xi$ is unimportant, except that its support is disjoint from $\mu$).
For a path $x = x_0, x_1, \ldots, x_k = y$ in $\Gamma$, let $\pi_{x \to y}$ be the function on the edges which takes the value $\tfrac12$ on the edges $(x_{i-1},x_i)$, $-\tfrac12$ on the edges $(x_i,x_{i-1})$ and $0$ elsewhere (if the path uses an edge several times, the values add up).
Then $\nabla^* \pi_{x \to y} = \delta_y - \delta_x$, and $\langle \nabla f \mid \pi_{x \to y} \rangle = f(y) - f(x)$ for any $f: X \to \rr$. If the path is a geodesic, then $\|\pi_{x \to y}\|_{\ell^q(E)} = 2^{-1/p} d(x,y)^{1/q}$ for $1 \leq q \leq \infty$ and $p = q/(q-1)$.
The edge boundary of a finite set $F \subset X$ is $\del F := \{ (x,y) \in E \mid x \in F, y \notin F\}$, so that $\|\nabla \un_F\|_{\ell^1} = 2 |\del F|$.

One of the (many) criteria which F{\o}lner's work contains is
\begin{teo}\label{tfolner}
Let $\Gamma = (X,E)$ be a Cayley graph of a discrete group $G$.
Then $G$ is non-amenable if and only if there is a $K>0$ so that for any finite set $F \subset X$ there is a transport pattern $\tau$ from $\un_F$ to some $\xi$ so that $\xi$ is supported on $F^\comp$ and $\|\tau\|_{\ell^\infty} \leq K$.
\end{teo}
To do so let us introduce a few quantities.
\begin{dfn}
The {\bfseries $\ell^p/\ell^q$-isoperimetric ratio} of a finite set $F$ is
\[
\Lambda^p_q(F) :=
\inf_{\mathrm{supp} f \subset F, \, f \neq 0}
\dfrac{ \|\nabla f\|_{\ell^p} }{\|f\|_{\ell^q}}
\]
An {\bfseries evacuation plan of $F$} is a transport pattern $\tau$ so that $\nabla^* \tau = \un_F - \xi$ where $\xi$ is a positive function supported on $F^\comp$.
The {\bfseries $\ell^p$-evacuation cost} of a set $F$ is
\[
 N^p(F) := \inf \{ \|\tau\|_{\ell^p} \mid \nabla^* \tau \equiv 1 \text{ on } F\}
\]
\end{dfn}
(With the sign convention above, it is $-\tau$ which transports $\un_F$ to $\xi$; this sign plays no role, since only norms of $\tau$ are considered.)

Note that in the definition of $N^p(F)$ no condition is imposed on $\nabla^*\tau$ outside $F$, so that $N^p(F)$ is at most the infimum of the norms of evacuation plans of $F$.
Theorem \ref{tfollp} below shows that the two infima coincide (and are attained).
Note also that one could define an evacuation plan (and correspondingly $N^p$) with the condition that $\nabla^*\tau \geq 1$ instead. This does not change the results, since transporting more mass never minimises the given norms.

A first important reduction is that only functions $\tau$ that are defined on the edges incident with $F$ need to be considered in the definition of $N^p(F)$.
Let $E_F := \{ (x,y) \in E \mid x \in F \text{ or } y \in F\}$, a finite set.
Since $\nabla^*\tau(x)$ only depends on the values of $\tau$ on the edges at $x$, replacing $\tau$ by $\tau \un_{E_F}$ does not change $\nabla^*\tau$ on $F$, and it does not increase any $\ell^p$-norm.
Hence
\[
N^p(F) = \inf \{ \|\tau\|_{\ell^p} \mid \tau \in \rr^{E_F} \text{ and } \nabla^* \tau \equiv 1 \text{ on } F\}.
\]
This is crucial, since it implies that we are only dealing with a finite dimensional vector space (and, in particular, the infimum is a minimum as soon as the set is non-empty).

The main result of this section is
\begin{teo}\label{tfollp}
Let $F$ be a non-empty finite set in an infinite connected graph of bounded valency, let $p \in [1,\infty]$ and let $q = \frac{p}{p-1}$ be the H\"older conjugate of $p$. Then
\[
\Lambda^p_1(F) = \dfrac{1}{N^q(F)}.
\]
Furthermore, the infimum defining $N^q(F)$ is attained by an evacuation plan of $F$ supported on $E_F$.
\end{teo}
\begin{proof}
The proof will be split in four parts for convenience: basic remarks, $\geq$, $\leq$ and evacuation plans.

{\bfseries Remarks.}
Since the graph is infinite and connected, no non-zero function supported on the finite set $F$ is constant, so $\Lambda^p_1(F) >0$.
(If $F$ were allowed to contain a finite connected component of the graph, then $\Lambda^p_1(F)$ would be zero, since any constant function on that component has $\nabla f \equiv 0$; on the other hand, the infimum in $N^q(F)$ would be over an empty set, so $N^q(F) = + \infty$. Indeed, for any function $\tau$ of finite support $\sum_{x \in C} \nabla^*\tau(x) =0$ for every connected component $C$, which contradicts $\nabla^*\tau \equiv 1$ on $C$.)

As a warm-up, let us note that $N^q(F) < \infty$.
Indeed, let $F_1, \ldots, F_k$ be the connected components of the subgraph induced by $F$.
Since the graph is infinite and connected, for each $j$ there is a vertex $y_j \notin F$ adjacent to $F_j$, and every $x \in F_j$ is joined to $y_j$ by a path inside $F_j \cup \{y_j\}$, which uses only edges in $E_F$.
Then $\nabla^* \pi_{y_j \to x} = \delta_x - \delta_{y_j}$, so $\tau_0 := \sum_j \sum_{x \in F_j} \pi_{y_j \to x}$ satisfies $\nabla^*\tau_0 = \un_F - \sum_j |F_j| \delta_{y_j}$: it is an evacuation plan, supported on $E_F$.

{\bfseries Proof of $\geq$.}
Let $\tau$ be such that $\nabla^* \tau \equiv 1$ on $F$ and let $f \neq 0$ be supported on $F$.
Since $|\nabla |f|| \leq |\nabla f|$ pointwise and $\| |f| \|_{\ell^1} = \|f\|_{\ell^1}$, one may assume $f \geq 0$.
Then
\[
\| f\|_{\ell^1} = \sum_{x \in F} f(x)
= \langle f \mid \nabla^* \tau \rangle
= \langle \nabla f \mid \tau \rangle
\leq \|\nabla f\|_{\ell^p} \| \tau\|_{\ell^q}.
\]
Hence $\| \tau\|_{\ell^q} \geq \| f\|_{\ell^1} / \|\nabla f\|_{\ell^p}$, and taking the infimum over $\tau$ and the supremum over $f$ gives $N^q(F) \geq 1/\Lambda^p_1(F)$.

{\bfseries Proof of $\leq$.}
By the reduction above, one may work in the finite dimensional space $\rr^{E_F}$.
Let $\mathcal{T} := \{ \tau \in \rr^{E_F} \mid \nabla^* \tau \equiv 1 \text{ on } F\}$, which is non-empty by the warm-up.
Assume that there are no $\tau \in \mathcal{T}$ with $\|\tau\|_q \leq N$.
Then the closed ball $B_N$ of radius $N$ in $(\rr^{E_F}, \| \cdot \|_{\ell^q})$ does not intersect $\mathcal{T}$.
Since $\mathcal{T}$ (which equals $\tau_0 + \ker A$, where $A: \rr^{E_F} \to \rr^F$ is the linear map $\tau \mapsto (\nabla^* \tau)_{|F}$) is closed and convex, and $B_N$ is compact and convex, the Hahn--Banach theorem implies the existence of a $g \in \rr^{E_F}$ and a real $r$ such that
(i) $\langle g \mid b \rangle < r $ for all $b \in B_N$
and
(ii) $\langle g \mid \tau \rangle > r$ for any $\tau \in \mathcal{T}$.

Note that (ii) implies that $\langle g \mid c \rangle =0$ for any $c \in \ker A$, \ie for any $c \in \rr^{E_F}$ such that $\nabla^*c =0$ on $F$.
Otherwise for any $\tau \in \mathcal{T}$, $\tau + \lambda c$ is also in $\mathcal{T}$ for any $\lambda \in \rr$ and (ii) could not hold.
So $g \in (\ker A)^\perp = \img A^*$.
The adjoint of $A$ is easy to compute: for $h \in \rr^F$, extended by $0$ outside $F$, $\langle A\tau \mid h \rangle_F = \langle \nabla^*\tau \mid h \rangle_X = \langle \tau \mid \nabla h \rangle_E$, and $\nabla h$ is supported on $E_F$; hence $A^* h = \nabla h$.
This means that $g = \nabla f$ for some function $f$ supported on $F$, and $f \neq 0$ since $g$ separates two non-empty sets.

Use (i) \& (ii) to get that
\[
\langle \nabla f \mid \tau \rangle > \langle \nabla f \mid b \rangle
\qquad \forall b \in B_N, \forall \tau \in \mathcal{T}
\]
Since the norm is the same as the weak-norm (\ie $\sup_{\|b\|_{\ell^q} \leq 1} \langle \nabla f \mid b \rangle = \|\nabla f\|_{\ell^p}$), the right hand side attains the value $N\|\nabla f\|_{\ell^p}$, and this implies
\[
\langle \nabla f \mid \tau \rangle > N \| \nabla f \|_{\ell^p}
\qquad \forall \tau \in \mathcal{T}
\]
Since $\langle \nabla f \mid \tau \rangle = \langle f \mid \nabla^* \tau \rangle$ and $\nabla^* \tau \equiv 1$ on $F$ one gets
\[
\sum_{x \in F} f(x) > N \| \nabla f \|_{\ell^p}
\]
Taking $f' = |f|$ only reduces the gradient and does not decrease the left-hand side.
So $f$ may be assumed positive and the inequality reads $\tfrac{1}{N} > \frac{ \| \nabla f\|_{\ell^p} }{\| f\|_{\ell^1}} \geq \Lambda^p_1(F)$. Since this holds for every $N < N^q(F)$, the proof of $\leq$ is complete.

{\bfseries Evacuation plans.}
Assume first $1<p<\infty$.
Let $f \geq 0$ be supported on $F$ and realise the minimum in $\Lambda^p_1(F)$ (this is a minimum of a continuous function on the compact set $\{ f \in \rr^F \mid \|f\|_{\ell^1} = 1\}$, and $|f|$ is a minimiser if $f$ is), and let $\tau \in \mathcal{T}$ realise the minimum $N^q(F)$.
By the two previous parts, all the inequalities in the proof of $\geq$ are equalities for this pair:
\[
\|f\|_{\ell^1} = \langle \nabla f \mid \tau \rangle = \|\nabla f\|_{\ell^p} \|\tau\|_{\ell^q}.
\]
By the equality case in H\"older's inequality, $\tau = \lambda\, |\nabla f|^{p-2} \nabla f$ for some $\lambda >0$ (with the convention $0^{p-2} \cdot 0 = 0$).
Let $x \notin F$. Then $f(x) = 0$ and, for every neighbour $y$ of $x$, $\nabla f(y,x) = -f(y) \leq 0$, hence $\tau(y,x) \leq 0$ and
\[
\nabla^*\tau(x) = 2 \sum_{y \sim x} \tau(y,x) \leq 0.
\]
So $\xi := \un_F - \nabla^*\tau$ is positive and supported on $F^\comp$, \ie $\tau$ is an evacuation plan (and it is supported on $E_F$ by construction).

The cases $p = 1$ and $p = \infty$ follow by a limiting argument.
For $1 < p < \infty$ let $\tau_p$ be the evacuation plan just constructed, so that $\|\tau_p\|_{\ell^q} = 1/\Lambda^p_1(F)$.
The function $p \mapsto \Lambda^p_1(F)$ is continuous on $[1,\infty]$ (it is the minimum over the compact set $\{\|f\|_{\ell^1} =1\} \subset \rr^F$ of a function which is jointly continuous in $(f,p)$).
Since all norms on $\rr^{E_F}$ are equivalent, the $\tau_p$ stay in a bounded set as $p \to 1$ (resp. $p \to \infty$), and a subsequence converges to some $\tau$.
The conditions ``$\nabla^*\tau \equiv 1$ on $F$ and $\nabla^*\tau \leq 0$ on $F^\comp$'' are closed, so $\tau$ is an evacuation plan, and $\|\tau\|_{\ell^q} = \lim \|\tau_p\|_{\ell^{q_p}} = 1/\Lambda^p_1(F)$ for $p = 1$ (resp. $p = \infty$), where $q_p$ is the conjugate exponent of the approximating $p$'s.
By the first part, $\tau$ realises $N^q(F)$.
\end{proof}

\begin{rmk}\label{rmk-folner}
To complete the bridge with the ``usual'' criterion of F{\o}lner, consider $p=1$ and $q = \infty$.
First, assume $\tau$ is an evacuation plan for $F$, then
\[
|F|
= \langle \nabla^* \tau \mid \un_F \rangle
= \langle \tau \mid \nabla \un_F \rangle
\leq \|\tau\|_{\ell^\infty(\del F)}\, 2|\del F|,
\]
so that $\dfrac{1}{N^\infty(F)} \leq \dfrac{2|\del F|}{|F|}$; this is also the case $f = \un_F$ of $\Lambda^1_1(F) \leq \|\nabla \un_F\|_{\ell^1}/\|\un_F\|_{\ell^1}$.
Note that here only the norm on the boundary of $F$ comes in.

For the reverse inequality, the co-area formula shows that $\Lambda^1_1(F)$ is realised by characteristic functions.
This is a standard slicing or layer-cake argument.
Indeed, for $f \geq 0$ finitely supported,
\[
\|\nabla f\|_{\ell^1} = \int_0^\infty \|\nabla \un_{\{f > s\}}\|_{\ell^1} \, \dd s = \int_0^\infty 2 |\del \{f>s\}| \, \dd s
\quad \text{and} \quad
\|f\|_{\ell^1} = \int_0^\infty |\{f > s\}| \, \dd s,
\]
since $|f(y) - f(x)| = \int_0^\infty |\un_{\{f>s\}}(y) - \un_{\{f>s\}}(x)| \, \dd s$.
If $\mathrm{supp} f \subset F$, all the level sets $\{f>s\}$ (for $s \geq 0$) are subsets of $F$, so $\|\nabla f\|_{\ell^1} \geq \min_{\vide \neq F' \subset F} \frac{2|\del F'|}{|F'|} \|f\|_{\ell^1}$.
Hence
\[
\frac{1}{N^\infty(F)} = \Lambda^1_1(F) = \min_{\vide \neq F' \subset F} \frac{2|\del F'|}{|F'|}.
\]
In particular, $\inf_F |\del F|/|F| >0$ (\ie the graph is non-amenable, by F{\o}lner's criterion in terms of isoperimetry) if and only if $\sup_F N^\infty(F) < \infty$, and by Theorem \ref{tfollp} the evacuation costs $N^\infty(F)$ are realised by evacuation plans.
This gives a proof of Theorem \ref{tfolner} (from the isoperimetric version of F{\o}lner's criterion) which does not use Farkas' lemma, with the explicit constant $K = \tfrac12 \big(\inf_F |\del F|/|F|\big)^{-1}$.
\end{rmk}

\begin{rmk}
Another way to state this theorem which is more in accordance with dual representation of norms is
\[
 \inf \{ \|\tau\|_{\ell^p} \mid \nabla^* \tau \equiv 1 \text{ on } F\}
=
\sup_{\mathrm{supp} f \subset F}
\dfrac{\|f\|_{\ell^1}}{ \|\nabla f\|_{\ell^q} }
\]
Indeed in the case $p=1$, the $\ell^1$-norm on transport patterns corresponds to the Wasserstein distance between the measures to be transported (with the present normalisation, $\|\tau\|_{\ell^1}$ counts each unit of mass once per edge it crosses). Hence if one scales $f$ on the right-hand-side so that $\| \nabla f \|_{\ell^\infty} = 1$ (\ie $f$ is 1-Lipschitz), then
\[
\inf \{ \|\tau\|_{\ell^1} \mid \nabla^* \tau \equiv 1 \text{ on } F\} =
\sup_{\mathrm{supp} f \subset F, \; f \text{ 1-Lip.}} \|f\|_{\ell^1}
= \sum_{x \in F} d(x, F^\comp).
\]
The last equality holds because $f(x) = d(x,F^\comp)$ is the largest 1-Lipschitz function vanishing outside $F$; it expresses the obvious fact that the cheapest way to evacuate $F$ is to send each unit of mass to a nearest point outside $F$.
\end{rmk}

\begin{lem}\label{lN2}
Let $F$ be a non-empty finite set in an infinite connected graph of bounded valency. Then
\[
N^2(F) = \inf \{ \| \nabla f\|_{\ell^2} \mid f: X \to \rr, \ \nabla f \in \ell^2(E) \text{ and } \nabla^*\nabla f \equiv 1 \text{ on } F\}.
\]
Furthermore, the infimum is attained by a unique function $g$ supported on $F$, namely the solution of the Dirichlet problem $\nabla^*\nabla g \equiv 1$ on $F$, $g \equiv 0$ on $F^\comp$, and $N^2(F)^2 = \sum_{x \in F} g(x)$.
\end{lem}
\begin{proof}
If $\nabla f \in \ell^2(E)$ and $\nabla^*\nabla f \equiv 1$ on $F$, then $\tau := \nabla f$ is admissible in the definition of $N^2(F)$ (for $\tau \in \ell^2(E)$ rather than finitely supported; but, by the reduction above, $\tau \un_{E_F}$ is admissible, and has smaller norm). Hence $N^2(F) \leq \|\nabla f\|_{\ell^2}$.

Conversely, let $\tau \in \rr^{E_F}$ realise $N^2(F)$ (it exists by the reduction above; it is unique since $\mathcal{T}$ is an affine subspace and the $\ell^2$-norm is strictly convex).
Minimality means that for any $c \in \rr^{E_F}$ with $\nabla^* c \equiv 0$ on $F$, the function $t \mapsto \|\tau + t c\|_{\ell^2}^2$ has zero derivative at $t=0$, \ie $\langle \tau \mid c \rangle =0$.
So $\tau \in (\ker A)^\perp = \img A^*$, and, as in the proof of Theorem \ref{tfollp}, $\tau = \nabla g$ for some $g$ supported on $F$.
(This is also the case $p=2$ of the equality case in H\"older's inequality in the proof of Theorem \ref{tfollp}.)
Then $\nabla^*\nabla g = \nabla^*\tau \equiv 1$ on $F$, so $g$ is admissible on the right-hand side and $\|\nabla g\|_{\ell^2} = N^2(F)$.

The function $g$ is the unique solution of the Dirichlet problem: if $g'$ is another one, then $u = g - g'$ is supported on $F$ and $\nabla^*\nabla u \equiv 0$ on $F$, so $\|\nabla u\|^2_{\ell^2} = \langle u \mid \nabla^*\nabla u \rangle = 0$ and $u$ is constant, hence $u = 0$ (the graph is infinite and connected).
Finally, $N^2(F)^2 = \langle \nabla g \mid \nabla g \rangle = \langle g \mid \nabla^*\nabla g \rangle = \sum_{x \in F} g(x)$.
\end{proof}
\begin{rmk}[$p$-harmonic functions]\label{rmk-ptorsion}
The proof of Theorem \ref{tfollp} gives the analogue of Lemma \ref{lN2} for $1<p<\infty$.
Let $\Delta_p g := \nabla^*\big( |\nabla g|^{p-2} \nabla g \big)$ be the $p$-Laplacian.
With $f$ and $\tau = \lambda |\nabla f|^{p-2}\nabla f$ as in the part ``Evacuation plans'' of that proof, the function $g := \lambda^{1/(p-1)} f$ is supported on $F$ and satisfies $|\nabla g|^{p-2}\nabla g = \tau$, hence
\[
\Delta_p g \equiv 1 \text{ on } F, \qquad g \equiv 0 \text{ on } F^\comp,
\]
\ie $g$ is the $p$-torsion function of $F$ (it is unique, by strict monotonicity of the $p$-Laplacian).
Moreover $\|\tau\|_{\ell^q}^q = \|\nabla g\|_{\ell^p}^p = \langle \nabla g \mid \tau \rangle = \langle g \mid \nabla^*\tau \rangle = \sum_{x \in F} g(x)$, so that
\[
N^q(F)^q = \sum_{x \in F} g(x),
\]
which is Lemma \ref{lN2} for $p = q = 2$.
So the $\ell^q$-evacuation cost of $F$ is given by the solution of a $p$-harmonic (Dirichlet) problem; this is the link with $\ell^p$-cohomology exploited in \S{}\ref{s-lptransp}.
\end{rmk}
\begin{rmk}[Link with exit times]\label{rmk-N2exit}
In a $D$-regular graph (\eg a Cayley graph with $D = |S|$), $\nabla^*\nabla = 2D(\Id - \cP)$, where $\cP$ is the Markov operator of the simple random walk (\S{}\ref{ss-graphs}).
Hence the function $g$ of Lemma \ref{lN2} is $g(x) = \frac{1}{2D} \ee_x[\tau_F]$, where $\tau_F$ is the exit time of $F$ (the first time the walk is outside $F$): indeed $x \mapsto \ee_x[\tau_F]$ vanishes outside $F$ and satisfies $(\Id - \cP) \ee_\cdot[\tau_F] = 1$ on $F$.
Consequently,
\[
N^2(F)^2 = \frac{1}{2D} \sum_{x \in F} \ee_x[\tau_F],
\]
and, by Theorem \ref{tfollp}, $\Lambda^2_1(F)^{-2}$ is the sum of the expected exit times of $F$ over all starting points in $F$ (up to the factor $2D$).
\end{rmk}

\section{\texorpdfstring{$\ell^p$}{lp}-estimates on transport}\label{s-lptransp}

Theorem \ref{tfollp} can be adapted to give estimates on the norm of a transport between two mass distributions. However, there are a few pitfalls in this context. The first one is that Theorem \ref{tfollp} only happens in a finite dimensional set-up. This is seen in the proof as the function $f$ is constant outside $F$. But this is also obvious from context since the norm of the evacuation plan only increases if it transports masses farther than any vertex adjacent with $F$.

\subsection{\texorpdfstring{$\ell^p$}{lp}-cohomology}
In this section, $\Gm = (X,E)$ is a graph of bounded valency (with valency at most $D$), which is \emph{not} assumed to be connected.
The conventions are those of \S{}\ref{ss-graphs}.
Since the valency is bounded, $\nabla: \ell^r(X) \to \ell^r(E)$ and $\nabla^*: \ell^r(E) \to \ell^r(X)$ are bounded for every $r \in [1,\infty]$; in particular $\nabla^*\tau(x)$ depends continuously on $\tau \in \ell^r(E)$.
Throughout, $1<p<\infty$ and $q = p/(p-1)$.
Let
\[
\mathsf{D}^p(X) := \{ f: X \to \rr \mid \nabla f \in \ell^p(E) \}
\qquad \text{and} \qquad
\mathsf{BD}^p(X) := \mathsf{D}^p(X) \cap \ell^\infty(X).
\]
Recall (see \cite{Go-frontier}) that the reduced $\ell^p$-cohomology in degree one is
\[
\ssl{\ell^p H}^1(X) := \nabla \mathsf{D}^p(X) \big/ \srl{\nabla \ell^p(X)}^{\ell^p(E)},
\]
and note that $\srl{\nabla \ell^p(X)} = \srl{\nabla \ell^0(X)}$ where $\ell^0(X)$ denotes the finitely supported functions on $X$ (since $\ell^0(X)$ is dense in $\ell^p(X)$ and $\nabla$ is bounded).

\begin{rmk}\label{relem}
Two elementary facts will be used repeatedly.
(1) $\nabla \mathsf{D}^p(X)$ is closed in $\ell^p(E)$: it is the set of $g \in \ell^p(E)$ such that $\langle g \mid c \rangle = 0$ for every finitely supported $c$ with $\nabla^* c = 0$ (indeed, such a $g$ sums to zero along every cycle, so it is the gradient of its path integrals; conversely $\langle \nabla f \mid c \rangle = \langle f \mid \nabla^* c \rangle = 0$ since $c$ is finitely supported).
(2) $\nabla \mathsf{BD}^p(X)$ is dense in $\nabla \mathsf{D}^p(X)$: if $f \in \mathsf{D}^p(X)$ and $f_n := \max(-n, \min(f,n))$, then $f_n \in \mathsf{BD}^p(X)$, $|\nabla f_n| \leq |\nabla f|$ and $\nabla f_n \to \nabla f$ pointwise, so $\nabla f_n \to \nabla f$ in $\ell^p(E)$ by dominated convergence.

See \cite[\S{}2.1 and the proof of Lemma 2.1]{Go15} for a more detailed exposition.
\end{rmk}

In the notation of \cite[\S{}2]{Go22} for cuts and flows, let
\begin{gather*}
\mb{K}_p := \nabla \D^p(X), \qquad \mb{k}_p := \srl{\nabla \ell^0(X)}^{\ell^p(E)}, \\
\mb{F}_q := \ker\nabla^* \cap \ell^q(E), \qquad \mb{f}_q := \srl{\{\sigma \in \ell^0(E) \mid \nabla^*\sigma = 0\}}^{\ell^q(E)},
\end{gather*}
so that $\lph(X) = \mb{K}_p/\mb{k}_p$. The four equalities of the next lemma are \cite[Lemma 2.12]{Go22}.
\begin{lem}\label{lannih}
$\mb{K}_p = \mb{f}_q^\perp$, $\mb{F}_q = \mb{k}_p^\perp$, $\mb{f}_q = \mb{K}_p^\perp$ and $\mb{k}_p = \mb{F}_q^\perp$. Hence $\lph(X) = \{0\}$ if and only if $\mb{F}_q = \mb{f}_q$, and $\mb{F}_q/\mb{f}_q$ is the dual of $\lph(X)$. If $\Gm$ is connected and $o \in X$, then $\nabla$ induces an isomorphism from $\D^p(X)/\srl{\ell^p(X) + \rr}$ onto $\lph(X)$, where $\D^p(X)$ is normed by $\|\nabla u\|_{\ell^p(E)} + |u(o)|$.
\end{lem}
\begin{proof}
The first equality is Remark \ref{relem}(1), and $\pgen{\nabla\delta_x \mid \tau} = \nabla^*\tau(x)$ gives $\mb{F}_q = \mb{k}_p^\perp$. The other two equalities follow by reflexivity, and $(\mb{K}_p/\mb{k}_p)^* = \mb{k}_p^\perp/\mb{K}_p^\perp = \mb{F}_q/\mb{f}_q$. If $\Gm$ is connected, $\nabla : \D^p(X) \to \mb{K}_p$ is onto, with kernel the constants, and $\|\nabla u\|_{\ell^p(E)}$ is the quotient norm of $u + \rr$ in $\D^p(X)/\rr$. So $\nabla$ is an isometric isomorphism from $\D^p(X)/\rr$ onto $\mb{K}_p$, and it maps the closure of $\ell^p(X)+\rr$ onto the closure of $\nabla\ell^p(X)$, which is $\mb{k}_p$.
\end{proof}

\subsection{A pitfall: transport to infinity}
The following lemma, contained in the proofs of \cite[Lemma 3.13]{Go15} and \cite[Lemma 4.7]{Go-frontier}, will be useful to give a clear example of this pitfall.
\begin{lem}\label{tlpgreen-l}
Let $\Gm = (X,E)$ be a $D$-regular graph which satisfies a $d$-dimensional isoperimetric profile (\ie there exists a constant $K$ such that $|\del F| \geq K |F|^{(d-1)/d}$). Assume $d>2$ and let $r > \tfrac{d}{d-2}$. Then there is a constant $K'$ such that for any $x \in X$ there is a function $g_x$ with $\nabla^* \nabla g_x = \delta_x$ and $\|g_x\|_{\ell^r(X)} \leq K'$.
\end{lem}
The function $g_x$ is simply Green's kernel, $g_x = \tfrac{1}{2D}\sum_{n \geq 0} \cP^n\delta_x$ (recall that $\nabla^*\nabla = 2D(\Id - \cP)$ on a $D$-regular graph, \S{}\ref{ss-graphs}), and the proof follows from heat kernel estimates: $d$-dimensional isoperimetry gives $\|\cP^n\delta_x\|_{\ell^\infty} \leq C n^{-d/2}$, hence $\|\cP^n\delta_x\|_{\ell^r} \leq C^{1/r'} n^{-d/(2r')}$ by H\"older's inequality (with $r' = r/(r-1)$), and this is summable if and only if $r > \tfrac{d}{d-2}$, see Woess \cite[(14.5) Corollary (a)]{Woe} and the proof of \cite[Lemma 4.7]{Go-frontier}.
Any group with superpolynomial growth has a $d$-dimensional isoperimetric profile for all $d$ in any Cayley graph, hence, in such graphs, Green's kernel belongs to $\ell^r$ for any $r>1$.

The next example shows that, in $\ell^r(E)$ alone, mass may be transported to infinity, and even between different connected components.
\begin{exa}\label{exalp}
Let $\Gm$ be as in Lemma \ref{tlpgreen-l} and $r>\tfrac{d}{d-2}$.
Then for \emph{any} $\mu,\xi \in \ell^1(X)$ (no condition on their total masses) there is a $\tau \in \ell^r(E)$ with $\nabla^*\tau = \xi-\mu$ and $\|\tau\|_{\ell^r} \leq 2D^{1/r} K' \|\xi - \mu\|_{\ell^1}$.
Indeed, let $g_x$ be as in Lemma \ref{tlpgreen-l} and $\tau := \sum_x \big(\xi(x) - \mu(x)\big) \nabla g_x$.
The series converges absolutely in $\ell^r(E)$, since $\|\nabla g_x\|_{\ell^r} \leq 2D^{1/r} \|g_x\|_{\ell^r} \leq 2D^{1/r}K'$, and $\nabla^* \tau = \xi - \mu$ by continuity of $\nabla^*$.

There was no assumption on connected components either.
If $\Gm$ is made of two disconnected copies of a Cayley graph of a group with superpolynomial growth, and $\mu$ has support in one copy while $\xi$ has support in the other one, then it seems like there would be a transport pattern from $\mu$ to $\xi$.
The problem is that the Green's kernel transports mass to infinity.
Hence $\tau$ is actually not a transport pattern between $\mu$ and $\xi$, but between these masses and the corresponding infinity of their connected components.
If both measures $\mu$ and $\xi$ lie in the same connected component, this problem might still arise, as the ``infinity'' might not be a single point; Proposition \ref{plpcohom} below shows that this happens exactly when the reduced $\ell^p$-cohomology in degree one does not vanish.
\end{exa}

Hence the $\ell^q(E)$ norm on transport patterns is not sufficient to control convergence. One needs to look at a different norm.
\begin{dfn}
The $\ell^q$-transport space $\mathcal{T}^q$ is the completion of the finitely supported functions $\tau:E \to \rr$ with respect to the norm $\| \tau \|_{\mathcal{T}^q} = \| \tau\|_{\ell^q(E)} + \| \nabla^* \tau \|_{\ell^1(X)}$.
\end{dfn}
Since both $\tau \mapsto \tau$ and $\tau \mapsto \nabla^*\tau$ are continuous for the pointwise topology, an element of $\mathcal{T}^q$ is determined by its first coordinate, and $\mathcal{T}^q$ is identified with a subspace of $\ell^q(E)$: $\tau \in \mathcal{T}^q$ if and only if there are finitely supported $\tau_n$ with $\tau_n \to \tau$ in $\ell^q(E)$ and $\nabla^*\tau_n \to \nabla^*\tau$ in $\ell^1(X)$.
The following lemma shows the relevance of this subspace.
\begin{lem}\label{ltq-carac}
Let $1 \leq q < \infty$ and $\tau \in \ell^q(E)$. Then $\tau \in \mathcal{T}^q$ if and only if $\nabla^* \tau \in \ell^1(X)$ and
\begin{equation}\label{eqibp}\tag{Td}
\langle \nabla u \mid \tau \rangle = \langle u \mid \nabla^* \tau \rangle \qquad \text{for every } u \in \mathsf{BD}^p(X).
\end{equation}
In that case, \eqref{eqibp} also holds for every $u \in \mathsf{D}^p(X)$ such that $\sum_x |u(x)|\, |\nabla^*\tau(x)| < \infty$, and $\sum_{x \in C} \nabla^*\tau(x) = 0$ for every connected component $C$ of $\Gm$.
\end{lem}
\begin{proof}
If $\tau_n$ are finitely supported, $\tau_n \to \tau$ in $\ell^q(E)$ and $\nabla^*\tau_n \to \nabla^* \tau$ in $\ell^1(X)$, then \eqref{eqibp} holds for $\tau_n$ (the sums are finite) and passes to the limit, by H\"older's inequality on the left and since $u$ is bounded on the right.

Conversely, consider the closed subspace $\mathcal{G} := \srl{ \{ (\sigma, \nabla^* \sigma) \mid \sigma \text{ finitely supported} \} }$ of $\ell^q(E) \times \ell^1(X)$. The dual (of the latter) is $\ell^p(E) \times \ell^\infty(X)$.
By the Hahn--Banach theorem, $\mathcal{G}$ is the set of elements annihilated by every $(g,u) \in \ell^p(E) \times \ell^\infty(X)$ which vanishes on $\mathcal{G}$.
Such a $(g,u)$ satisfies $\langle g + \nabla u \mid \sigma \rangle = \langle g \mid \sigma \rangle + \langle u \mid \nabla^*\sigma \rangle = 0$ for every finitely supported $\sigma$, \ie $g = -\nabla u$. In particular $u \in \mathsf{D}^p(X)$, and since $u \in \ell^\infty(X)$, $u \in \mathsf{BD}^p(X)$.
Hence $(\tau, \nabla^*\tau) \in \mathcal{G}$ if and only if $-\langle \nabla u \mid \tau \rangle + \langle u \mid \nabla^*\tau \rangle = 0$ for every $u \in \mathsf{BD}^p(X)$, which is \eqref{eqibp}.

For the second statement, let $u \in \mathsf{D}^p(X)$ with $\sum_x |u|\,|\nabla^*\tau| < \infty$, and let $u_n$ be its truncations at levels $\pm n$.
Then $\nabla u_n \to \nabla u$ in $\ell^p(E)$ (Remark \ref{relem}(2)) and $\langle u_n \mid \nabla^*\tau\rangle \to \langle u \mid \nabla^* \tau \rangle$ by dominated convergence.
Finally, for a connected component $C$, $\un_C \in \mathsf{BD}^p(X)$ and $\nabla \un_C = 0$, so \eqref{eqibp} gives $\sum_C \nabla^*\tau = 0$.
\end{proof}
Without the integrability hypothesis, the right-hand side of \eqref{eqibp} need not be defined when $\nabla^*\tau$ is not finitely supported.
This is why the supremum in the next theorem is taken over bounded functions.

\subsection{Wasserstein as a Sobolev dual}
\begin{dfn}
For $\mu, \xi \in \ell^1(X)$, the $\ell^q$-transport cost from $\mu$ to $\xi$ is
\[
\mathsf{W}^q(\mu,\xi) := \inf \{ \|\tau\|_{\ell^q} \mid \tau \in \mathcal{T}^q_{\mu \to \xi} \},
\qquad \text{where }
\mathcal{T}^q_{\mu \to \xi} := \{ \tau \in \mathcal{T}^q \mid \nabla^* \tau = \xi - \mu \},
\]
with the convention $\inf \vide = +\infty$.
\end{dfn}
The letter $\mathsf{W}$ refers to Wasserstein distances.
For $q = 1$ and probability measures, $\mathsf{W}^1(\mu,\xi)$ is the Wasserstein (or Kantorovich--Rubinstein) distance $W_1$ for the graph distance, since a path function $\pi_{x \to y}$ along a geodesic has $\|\pi_{x\to y}\|_{\ell^1} = d(x,y)$ (see \cite[\S{}2]{Go-err} and Lemma \ref{lduality} below for finitely supported measures).
For $q>1$, $\mathsf{W}^q$ is \emph{not} the usual $q$-Wasserstein distance (where the cost of moving a unit of mass is the distance to the power $q$); it is rather a discrete negative Sobolev norm of $\xi - \mu$, as Theorem \ref{tlpdual} shows: it is the norm dual to the $\ell^p$-norm of the gradient.
This duality is the justification for the name.
The usual $p$-Wasserstein distance $W_p$ behaves more like a cost with exponent $1/p$: if a mass $\eps$ is moved along a geodesic of length $L$, with path function $\pi$, then $W_p = \eps^{1/p}L = 2^{-1/q}\sum_{e \in E}|\eps\pi(e)|^{1/p}$, whereas $\|\eps\pi\|_{\ell^q(E)} = 2^{-1/p}\eps L^{1/q}$. In particular $W_p$ is homogeneous of degree $1/p$ in the mass, and $\mathsf{W}^q$ of degree $1$ (Lemma \ref{lprop}(a)); see also Remark \ref{rwass}.

\begin{teo}\label{tlpdual}
Let $1<p<\infty$, $q = p/(p-1)$ and $\mu,\xi \in \ell^1(X)$. Then
\[
\mathsf{W}^q(\mu,\xi)
=
\sup \big\{ \langle u \mid \xi - \mu \rangle \;\big|\; u \in \mathsf{BD}^p(X),\ \|\nabla u\|_{\ell^p} \leq 1 \big\}
\in [0, +\infty].
\]
The supremum is unchanged if it is taken over all $u \in \mathsf{D}^p(X)$ with $\|\nabla u\|_{\ell^p} \leq 1$ and $\sum_x |u(x)|\, |\xi(x) - \mu(x)| < \infty$ (in particular over all of $\mathsf{D}^p(X)$ if $\mu$ and $\xi$ are finitely supported).
If it is finite, the infimum is attained, by a unique $\tau$.
\end{teo}
\begin{proof}
Let $\nu := \xi - \mu$ and let $S$ be the supremum on the right-hand side.

{\bfseries Proof of $\geq$.}
If $\tau \in \mathcal{T}^q_{\mu \to \xi}$ and $u \in \mathsf{BD}^p(X)$ with $\|\nabla u\|_{\ell^p} \leq 1$, then by Lemma \ref{ltq-carac}, $\langle u \mid \nu \rangle = \langle \nabla u \mid \tau \rangle \leq \|\tau\|_{\ell^q}$. The same holds for $u \in \mathsf{D}^p(X)$ with $\sum |u|\,|\nu| < \infty$, by the second part of Lemma \ref{ltq-carac}.
Hence $\mathsf{W}^q(\mu,\xi)$ is at least the supremum over this larger set of functions, which is itself at least $S$.

{\bfseries Proof of $\leq$.}
Assume $S < \infty$.
For every connected component $C$ and every $t \in \rr$, $t\un_C \in \mathsf{BD}^p(X)$ has zero gradient, so $t \nu(C) \leq S$, hence $\nu(C) = 0$.
Consider the linear subspace $V := \nabla \mathsf{BD}^p(X)$ of $\ell^p(E)$ and define $L: V \to \rr$ by $L(\nabla u) := \langle u \mid \nu \rangle$.
This is well defined: if $\nabla u = \nabla u'$, then $u - u'$ is a bounded function, constant (say equal to $c_C$) on each component $C$, so $\langle u - u' \mid \nu \rangle = \sum_C c_C \nu(C) = 0$ (the sum converges absolutely since $\nu \in \ell^1$).
By definition of $S$, $|L(g)| \leq S \|g\|_{\ell^p}$ for $g \in V$.
By the Hahn--Banach theorem, $L$ extends to a linear form on $\ell^p(E)$ of norm at most $S$; since $p<\infty$, it is represented by some $\tau \in \ell^q(E)$ (which may be taken anti-symmetric, replacing it by its anti-symmetric part, which does not increase the norm) with $\|\tau\|_{\ell^q} \leq S$ and $\langle \nabla u \mid \tau \rangle = \langle u \mid \nu \rangle$ for all $u \in \mathsf{BD}^p(X)$.
Taking $u = \delta_x$ gives $\nabla^*\tau(x) = \nu(x)$, so $\nabla^*\tau = \nu \in \ell^1(X)$, and \eqref{eqibp} holds.
By Lemma \ref{ltq-carac}, $\tau \in \mathcal{T}^q_{\mu \to \xi}$, so that $\mathsf{W}^q(\mu,\xi) \leq \|\tau\|_{\ell^q} \leq S$.
This also shows that the infimum is attained when it is finite; it is attained only once since $\mathcal{T}^q_{\mu \to \xi}$ is an affine subspace and the $\ell^q$-norm is strictly convex.
\end{proof}

\begin{rmk}
(1) If the masses of $\mu$ and $\xi$ differ on some connected component $C$, then both sides are $+\infty$: the supremum because of the functions $t \un_C$, and the infimum because $\nabla^*\tau$ sums to zero on $C$ for every $\tau \in \mathcal{T}^q$ (Lemma \ref{ltq-carac}).
In particular the transport of Example \ref{exalp} is not in $\mathcal{T}^q$.

(2) If $\mu$ and $\xi$ are finitely supported and have the same mass on each connected component, then $\mathcal{T}^q_{\mu \to \xi}$ is not empty, as can be seen by looking at a weighted sum of path functions $\pi_{x \to y}$, and both sides are finite.
For measures which are not finitely supported, this is not always true, see Example \ref{expastra}.

(3) The endpoint cases are not covered by the proof: for $p = 1$ (resp. $p=\infty$) the dual of $\ell^1(E)$ (resp. $\ell^\infty(E)$) is not the right space.
For finitely supported measures, the case $q=1$, $p = \infty$ is the Kantorovich--Rubinstein duality, see \cite[\S{}2]{Go-err} and Lemma \ref{lduality} below.
\end{rmk}

\begin{exa}\label{expastra}
Consider the usual Cayley graph of $\zz$ (the line).
Let $\mu,\xi$ be defined as $\mu = \sum_{n\geq 1} \tfrac{1}{2^n} \delta_{8^n}$ and $\xi = \sum_{n \geq 1} \tfrac{1}{2^n} \delta_{-8^n}$.
Then both $\mu$ and $\xi$ are probability measures.
Since the graph is a line (more generally, a tree) there is only one anti-symmetric $\tau \in \ell^q(E)$ with $\nabla^*\tau = \xi-\mu$: the difference of two such is divergence free, hence constant on the edges oriented towards $+\infty$, hence zero.
The mass at $8^n$ of $\mu$ needs to go through the identity.
As a consequence the mass crossing each edge between $8^{n-1}$ and $8^n$ equals $\sum_{k \geq n} 2^{-k} = 2^{-n+1}$, so that $|\tau| = 2^{-n}$ on these $7 \cdot 8^{n-1}$ edges (and on both orientations, with the normalisation of path functions).
Hence
\[
\| \tau \|_{\ell^q}^q \geq 2 \sum_{n \geq 1} 7 \cdot 8^{n-1} 2^{-qn},
\]
which converges if and only if $q>3$ (the edges in $[-8^n, 0]$ contribute in the same way).
So $\mathsf{W}^q(\mu,\xi) = +\infty$ for $q \leq 3$.
(By changing the value 8 to $2^i$, one gets examples with infinite cost for every $q \leq i$. It is not very difficult to devise an example with infinite cost for every $q$.)
For $q > 3$, $\tau \in \mathcal{T}^q$ (by Proposition \ref{plpcohom}(c) below, since $\ssl{\ell^pH}^1(\zz) = 0$).

By Theorem \ref{tlpdual}, the supremum is also infinite for $q \leq 3$, \ie $p \geq \tfrac32$.
This can be seen directly for $p > \tfrac32$.
The function which minimises the $\ell^p$-norm of the gradient among functions taking value $0$ for integers $\leq a$ and $1$ for integers $\geq b$ is the function which increases uniformly between $a$ and $b$. Let $f_{a,b}$ be this function, then $\| \nabla f_{a,b}\|_{\ell^p} = 2^{1/p} (b-a)^{-(p-1)/p}$.
Consider the bounded function $F_i = 2^{-1/p}(8^i-8^{i-1})^{(p-1)/p} f_{8^{i-1},8^{i}}$.
Then $\| \nabla F_i\|_{\ell^p} =1$, $\langle F_i \mid \xi \rangle =0$ and
\[
\langle F_i \mid \mu \rangle
= 2^{-1/p} (7 \cdot 8^{i-1})^{(p-1)/p} \sum_{n \geq i} 2^{-n}
= C_p\, 2^{(2-3/p)i},
\qquad C_p = 2^{1 - 1/p} (7/8)^{(p-1)/p}.
\]
Hence $\langle F_i \mid \mu - \xi \rangle$ tends to infinity if $p>3/2$.
(For $p = \tfrac32$ one needs to combine the $F_i$.)
\end{exa}

{\bfseries Comparison with transport in $\ell^q(E)$, and $\ell^p$-cohomology.}
For $\mu,\xi \in \ell^1(X)$, let
\[
\mathsf{W}^q_0(\mu,\xi) := \inf \{ \|\tau\|_{\ell^q} \mid \tau \in \ell^q(E),\ \nabla^*\tau = \xi - \mu \}
\]
be the cost when only the $\ell^q$-norm is taken into account. Obviously $\mathsf{W}^q_0 \leq \mathsf{W}^q$.
\begin{prop}\label{plpcohom}
Let $1<p<\infty$, $q = p/(p-1)$, and assume $\Gm$ is connected and infinite.
\begin{enumerate}\renewcommand{\labelenumi}{(\alph{enumi})}
\item For all $\mu, \xi \in \ell^1(X)$, $\mathsf{W}^q_0(\mu,\xi) = \sup \{ \langle f \mid \xi - \mu \rangle \mid f \text{ finitely supported},\ \|\nabla f\|_{\ell^p} \leq 1 \}$.
\item If $\sum_x \mu(x) \neq \sum_x \xi(x)$, then $\mathsf{W}^q(\mu,\xi) = \infty$, while $\mathsf{W}^q_0(\mu,\xi)$ may be finite (Example \ref{exalp}).
\item If $\ssl{\ell^pH}^1(X) = 0$ and $\sum_x \mu(x) = \sum_x \xi(x)$, then every $\tau \in \ell^q(E)$ with $\nabla^*\tau = \xi - \mu$ belongs to $\mathcal{T}^q$. In particular $\mathsf{W}^q_0(\mu,\xi) = \mathsf{W}^q(\mu,\xi)$.
\item Conversely, if $\mathsf{W}^q_0(\mu,\xi) = \mathsf{W}^q(\mu,\xi)$ for all finitely supported $\mu$, $\xi$ with the same total mass, then $\ssl{\ell^pH}^1(X) = 0$.
\end{enumerate}
\end{prop}
\begin{proof}
Let $\nu = \xi - \mu$.

(a) Since $\nabla f$ is finitely supported, $\langle \nabla f \mid \tau \rangle = \langle f \mid \nabla^*\tau \rangle$ for any $\tau \in \ell^q(E)$, which gives $\geq$.
For $\leq$, argue as in the proof of Theorem \ref{tlpdual}, with $V = \nabla \ell^0(X)$: $L(\nabla f) := \langle f \mid \nu \rangle$ is well defined since a finitely supported function with zero gradient vanishes ($\Gm$ is connected and infinite); a Hahn--Banach extension gives $\tau \in \ell^q(E)$ with $\|\tau\|_{\ell^q}$ at most the supremum, and $\nabla^* \tau = \nu$ (test against $f = \delta_x$).

(b) This is Remark (1) after Theorem \ref{tlpdual}.

(c) Let $\tau \in \ell^q(E)$ with $\nabla^*\tau = \nu \in \ell^1(X)$ and $\sum_x \nu(x) = 0$. By Lemma \ref{ltq-carac}, it suffices to check \eqref{eqibp}.
Let $u \in \mathsf{BD}^p(X)$ and $m := \|u\|_{\ell^\infty}$.
Since $\ssl{\ell^pH}^1(X) = 0$, there are finitely supported $f_n$ with $\nabla f_n \to \nabla u$ in $\ell^p(E)$.
Fix $o \in X$ and let $c_n := f_n(o) - u(o)$.
Since $\Gm$ is connected and $\nabla f_n \to \nabla u$ pointwise, $f_n - c_n \to u$ pointwise (compare the path integrals from $o$).
Let $T(s) := \max(-m, \min(s,m))$ and $w_n := T \circ (f_n - c_n)$.
Then $|w_n| \leq m$, $w_n \to T\circ u = u$ pointwise, and $|\nabla w_n| \leq |\nabla f_n|$ since $T$ is $1$-Lipschitz.
Hence $|\nabla w_n - \nabla u|^p \leq 2^{p-1}(|\nabla f_n|^p + |\nabla u|^p)$, where the right-hand side converges in $\ell^1(E)$ to $2^p |\nabla u|^p$, and the left-hand side tends to $0$ pointwise; by Fatou's lemma (applied to the difference), $\nabla w_n \to \nabla u$ in $\ell^p(E)$.
Now $w_n$ is equal to the constant $T(-c_n)$ outside the support of $f_n$, so $w_n - T(-c_n)$ is finitely supported and
\[
\langle \nabla w_n \mid \tau \rangle = \langle w_n - T(-c_n) \mid \nu \rangle = \langle w_n \mid \nu \rangle,
\]
since $\sum_x \nu(x) = 0$.
Letting $n \to \infty$, the left-hand side tends to $\langle \nabla u \mid \tau \rangle$ and the right-hand side to $\langle u \mid \nu \rangle$ by dominated convergence. This is \eqref{eqibp}.

(d) Let $K := \{ \tau \in \ell^q(E) \mid \nabla^*\tau = 0\}$ and $M := K \cap \mathcal{T}^q$.
By Lemma \ref{ltq-carac}, $M = \{ \tau \in \ell^q(E) \mid \langle \nabla u \mid \tau \rangle = 0 \ \forall u \in \mathsf{BD}^p(X) \}$ (taking $u = \delta_x$ shows that these $\tau$ are in $K$), so $M$ is closed, and $K = (\nabla \ell^0(X))^\perp$.
If $\sigma$ is finitely supported and $\nu = \nabla^*\sigma$ (every finitely supported $\nu$ with total mass $0$ is of this form), then $\mathsf{W}^q_0 = \mathrm{dist}_{\ell^q}(\sigma, K)$ and $\mathsf{W}^q = \mathrm{dist}_{\ell^q}(\sigma, M)$, as $\sigma \in \mathcal{T}^q$.
Both distance functions are $1$-Lipschitz, so if they agree on the dense subspace of finitely supported $\sigma$, they agree on $\ell^q(E)$; for $\sigma \in K$ this gives $\mathrm{dist}(\sigma, M) = 0$, so $K = M$.
Taking annihilators in $\ell^p(E)$ (which is reflexive), $\srl{\nabla \ell^0(X)} = K^\perp = M^\perp = \srl{\nabla \mathsf{BD}^p(X)} = \nabla \mathsf{D}^p(X)$, by Remark \ref{relem}. This is $\ssl{\ell^pH}^1(X) = 0$.
\end{proof}

\begin{rmk}
(1) Proposition \ref{plpcohom}(c) and Theorem \ref{tlpdual} show that, when $\ssl{\ell^pH}^1(X) = 0$ and $\Gm$ is connected, the transport cost between two mass distributions of the same total mass may be computed either in $\ell^q(E)$ or in $\mathcal{T}^q$, and tested either against finitely supported or against bounded functions.
For Cayley graphs, this is the case for instance if the group has a finitely supported symmetric generating measure with the Liouville property, by \cite[Theorem 1.2 and Corollary 3.14]{Go15} (see the list of examples in \cite[\S{}5.1]{Go-frontier}).
The ``infinity being a single point'' heuristic in Example \ref{exalp} also has a precise form: if $\ssl{\ell^pH}^1(X) = 0$ (and, for Cayley graphs, the group is not virtually nilpotent), every function with gradient in $\ell^p$ has a limit at infinity, see \cite[Proposition 4.5 and Corollary 4.9]{Go-frontier}.

(2) When $\ssl{\ell^pH}^1(X) \neq 0$, the two costs differ for some finitely supported $\mu$, $\xi$ with the same total mass, by Proposition \ref{plpcohom}(d).
For example, let $\Gm$ be made of two copies of $\zz^d$ with $d > 2p$, joined by one edge $(o_1,o_2)$.
Each copy is $p$-hyperbolic (since $\zz^d$ has $d$-dimensional isoperimetry and $d > 2p$, see \cite[Lemma 4.7]{Go-frontier}), \ie there is a $\kappa>0$ such that $\|\nabla h\|_{\ell^p}^p \geq \kappa |h(o_i)|^p$ for all finitely supported $h$ on the copy.
The function $u$ equal to $1$ on the first copy and $0$ on the second has $\nabla u$ supported on the joining edge.
If finitely supported $f_n$ had $\nabla f_n \to \nabla u$, then $f_n(o_1) \to 0$ and $f_n(o_2) \to 0$ by $p$-hyperbolicity of each copy, contradicting $f_n(o_1) - f_n(o_2) \to 1$. So $\ssl{\ell^pH}^1(X) \neq 0$.
In this graph, $\mathsf{W}^q_0$ allows to send the mass of $\mu$ to infinity in one copy and to bring it back from infinity in the other copy, without using the joining edge.
\end{rmk}

{\bfseries Finitely supported measures.}
Assume now that $\Gm$ is connected, and let $\nu \in \ell^0(X)$ with $\sum_x\nu(x) = 0$. A \emph{transport pattern} for $\nu$, or from $\mu$ to $\xi$ if $\nu = \xi - \mu$, is a $\tau \in \ell^0(E)$ with $\nabla^*\tau = \nu$. Transport patterns exist since $\Gm$ is connected (use path functions), and they belong to $\mc{T}^q_{\mu\to\xi}$; by Lemma \ref{lduality} below, $\W^q(\mu,\xi)$ is the infimum of their $\ell^q$-norms. We also write $\W^q(\nu)$ for $\W^q(\mu,\xi)$. For $q = 1$, we let $\W^1(\nu) = \TC(\nu)$ be the infimum of $\|\tau\|_{\ell^1(E)}$ over the transport patterns for $\nu$; this is the transport cost (the Wasserstein distance for the graph distance) of \cite[\S{}2]{Go-err}.

\begin{lem}[Duality]\label{lduality}
Let $\Gm$ be connected, $1 \leq q<\infty$, $p = q/(q-1) \in {]1,\infty]}$, and let $\nu \in \ell^0(X)$ with $\sum_x \nu(x) = 0$. Then
\[
\inf\big\{\|\tau\|_{\ell^q(E)} \;\big|\; \tau \in \ell^0(E),\ \nabla^*\tau = \nu\big\} = \sup\big\{ \pgen{u \mid \nu} \;\big|\; u \in \D^p(X),\ \|\nabla u\|_{\ell^p(E)} \leq 1 \big\}.
\]
If $1<q<\infty$, both sides are equal to $\W^q(\nu)$.
\end{lem}
\begin{proof}
If $\tau$ is a transport pattern for $\nu$ and $u \in \D^p(X)$, then $\pgen{u \mid \nu} = \pgen{u \mid \nabla^*\tau} = \pgen{\nabla u \mid \tau} \leq \|\nabla u\|_{\ell^p}\|\tau\|_{\ell^q}$ (this is \cite[Lemma 3.3]{Go15}), whence $\geq$.
Conversely, let $V$ be $\ell^0(E)$ with the $\ell^q$-norm, $Z \subseteq V$ the subspace of cycles and $\tau_0$ a transport pattern for $\nu$. The left-hand side is $\mr{dist}(\tau_0, Z)$ and, by the Hahn--Banach theorem, this is the supremum of $\pgen{g \mid \tau_0}$ over the $g \in \ell^p(E)$ with $\|g\|_{\ell^p} \leq 1$ and $g \perp Z$ (as $q<\infty$, the dual of $V$ is $\ell^p(E)$). By Remark \ref{relem}(1), whose proof also works for $p = \infty$, such a $g$ is $\nabla u$ for some $u \in \D^p(X)$, and $\pgen{\nabla u \mid \tau_0} = \pgen{u \mid \nu}$.
If $1<q<\infty$, Theorem \ref{tlpdual} shows that $\W^q(\nu)$ is equal to the right-hand side.
\end{proof}

\begin{lem}\label{lprop}
Let $\Gm$ be connected, let $\nu,\nu' \in \ell^0(X)$ with zero sum and $1 \leq q < \infty$.
\begin{enumerate}
\item[(a)] $\W^q(\nu+\nu') \leq \W^q(\nu) + \W^q(\nu')$, $\W^q(c\nu) = |c|\W^q(\nu)$, and $\W^q(\nu\circ\phi) = \W^q(\nu)$ for every automorphism $\phi$ of $\Gm$; in particular $\W^q(\lmd_\gm\nu) = \W^q(\nu)$ in a Cayley graph.
\item[(b)] $q \mapsto \W^q(\nu)$ is non-increasing.
\item[(c)] $\W^q(\nu) \leq \TC(\nu)^{1/q}\,\big(\tfrac14\|\nu\|_{\ell^1(X)}\big)^{1/p}$.
\end{enumerate}
\end{lem}
\begin{proof}
(a) is trivial and (b) follows from $\|\tau\|_{\ell^q} \leq \|\tau\|_{\ell^{q'}}$ for $q \geq q'$. For (c), take a pattern $\tau$ of cost $\TC(\nu)$ without cycles and a flow decomposition of it into paths of weights $c_i$, as in \cite[\S{}2]{Go-err}: then $\sum_i c_i = \frac12\|\nu\|_{\ell^1}$, and since the paths run along the direction of $\tau$, the mass $2|\tau(x,y)|$ crossing an edge is at most $\sum_i c_i$. Hence $\|\tau\|_{\ell^\infty} \leq \frac14\|\nu\|_{\ell^1}$, and $\|\tau\|_{\ell^q}^q \leq \|\tau\|_{\ell^\infty}^{q-1}\|\tau\|_{\ell^1}$.
\end{proof}
\section{Transport of random walks}\label{s-rw}

In this section $G$, $S$, $P$, $X_n$ and $\cP$ are as in \S\ref{ss-rw}, $1<p<\infty$ and $q = p/(p-1)$. Norms on $E$ and on $G$ refer to $\Gm = \cay(G,S)$, $\lph(G)$ is the reduced $\ell^p$-cohomology of $\Gm$, and $\D^p := \D^p(G)$ is normed by $\|\nabla u\|_{\ell^p(E)} + |u(e)|$, so that $\lph(G) \simeq \D^p/\srl{\ell^p(G) + \rr}^{\D^p}$ by Lemma \ref{lannih}; for $u \in \D^p$, $[u]$ is its cohomology class. By Lemma \ref{lprop}(a), $\W^q(\lmd_xP^n, \lmd_{xs}P^n) = \W^q(P^n,\lmd_sP^n)$, so it suffices to consider
\[
\W^q_s(n) := \W^q\big(P^n, \lmd_s P^n\big), \qquad s \in S,\ n \geq 0,
\]
and we let $\rho^q(n) := \sum_{k \geq n}\W^q(P^k,P^{k+1}) \in [0,\infty]$.

\subsection{Random walks and boundary values}\label{ss-randomwalks}

The first lemma is just a simple estimate that the transport from $P^n$ to $P^{n+1}$ is at most that of a random step.  Recall that $L_P$ is the first moment of $P$.
\begin{lem}[Random-step patterns, {\cite[\S{}3.2]{Go15}}]\label{lrandstep}
For $k \geq 0$, $\W^q(P^k,P^{k+1}) \leq L_P\, \|P^k\|_{\ell^q(G)}$. More precisely, there is a pattern $\sigma_k$ from $P^k$ to $P^{k+1}$ with $\|\sigma_k\|_{\ell^q} \leq L_P\|P^k\|_{\ell^q}$, supported on edges with both endpoints in $B_{(k+1)r_P}$.
\end{lem}
\begin{proof}
For $g$ in the support of $P$, let $\pi_g$ be the path function of a geodesic from $e$ to $g$ and put $\sigma_k := \sum_{y,g} P^k(y)P(g)\, \lmd_y\pi_g$. Then $\nabla^*\sigma_k = \sum_{y,g}P^k(y)P(g)(\delta_{yg} - \delta_y) = P^{k+1} - P^k$. Writing $\pi_g$ as a sum of $|g|$ path functions of single edges $(a_{i-1},a_i)$, and noting that $y \mapsto (ya_{i-1},ya_i)$ is injective, $\|\sum_y P^k(y)\lmd_y\pi_g\|_{\ell^q} \leq |g|\, \|P^k\|_{\ell^q}$.
\end{proof}

\begin{lem}\label{lheat}
\begin{enumerate}
\item[(a)] $\|P^k\|_{\ell^q(G)} \leq \big(\max_x P^k(x)\big)^{1/p}$ and $\max_x P^k(x) \leq P^{2\lfloor k/2 \rfloor}(e)$.
\item[(b)] If $G$ is not virtually nilpotent, then for every $d>0$ there is $C_d$ with $\max_x P^k(x) \leq C_d k^{-d/2}$ for all $k \geq 1$. If $G$ is virtually nilpotent of growth degree $d$, this holds for that $d$. In particular $\max_x P^k(x) \to 0$.
\item[(c)] $\rho^q(0) < \infty$ if $G$ is not virtually nilpotent, or virtually nilpotent of growth degree $d > 2p$.
\end{enumerate}
\end{lem}
In (a), the first inequality is H\"older's inequality $\|f\|_{\ell^q}^q \leq \|f\|_{\ell^\infty}^{q-1}\|f\|_{\ell^1}$, and the second is in Woess' book \cite[(14.2) Lemma (b)]{Woe} for even $k$; for $k = 2m+1$ use $P^{2m+1}(x) = \sum_gP(g)P^{2m}(g^{-1}x)$. Part (b) is \cite[(14.5) Corollary (a)]{Woe}: by Gromov's theorem \cite{Gro-polyn}, in the form of van den Dries \& Wilkie \cite{vDW}, a group which is not virtually nilpotent has $|B_r| \geq c_dr^d$ for every $d$ and $r \geq 1$, and a virtually nilpotent group of growth degree $d$ has $|B_r| \asymp r^d$ by Bass \cite{Bass} and Guivarc'h \cite{Guiv}; as $G$ is infinite, $d \geq 1$. Part (c) follows from (a), (b) and Lemma \ref{lrandstep}.

\begin{lem}\label{lonestep}
For all $n$ and $s \in S$, $|\W^q_s(n+1) - \W^q_s(n)| \leq 2\,\W^q(P^n,P^{n+1})$.
\end{lem}
\begin{proof}
$\lmd_sP^{n+1} - P^{n+1} = (\lmd_sP^{n+1} - \lmd_sP^n) + (\lmd_sP^n - P^n) + (P^n - P^{n+1})$, and Lemma \ref{lprop}(a).
\end{proof}

The following is \cite[Lemmas 3.6, 3.8 and 3.9]{Go15} (written there for simple random walks), recast with Lemma \ref{lduality}.
\begin{lem}\label{lbndval}
Assume $\rho^q(0)<\infty$. For $u \in \D^p$ and $x \in G$ the limit $\tilde u(x) := \lim_n \cP^nu(x)$ exists and $|\tilde u(x) - \cP^nu(x)| \leq \rho^q(n)\|\nabla u\|_{\ell^p}$. Moreover:
\begin{enumerate}
\item[(a)] $\tilde u$ is $P$-harmonic, $u \mapsto \tilde u$ is linear, $(\lmd_\gm u)^\sim = \lmd_\gm\tilde u$, $(u+c)^\sim = \tilde u + c$, and $|\tilde u(x)-\tilde u(y)| \leq (\W^q(\delta_x,\delta_y) + 2\rho^q(0))\|\nabla u\|_{\ell^p}$;
\item[(b)] $u - \tilde u$ tends to $0$ at infinity; hence $\nabla\tilde u \in c_0(E)$, and $\|\tilde u\|_{\ell^\infty} \leq \|u\|_{\ell^\infty}$ if $u$ is bounded;
\item[(c)] if $u \in \srl{\ell^p(G) + \rr}^{\D^p}$, then $\tilde u$ is constant;
\item[(d)] if $\tilde u$ is constant, then $[u] = 0$ in $\ssl{\ell^pH}^1(G)$.
\end{enumerate}
\end{lem}
\begin{proof}
$|\cP^{k+1}u(x) - \cP^ku(x)| = |\pgen{u \mid \lmd_x(P^{k+1}-P^k)}| \leq \W^q(P^k,P^{k+1})\|\nabla u\|_{\ell^p}$ by Lemma \ref{lduality} and left invariance; summing over $k \geq n$ gives the first claims. (a) follows from $\cP$ having finite range and commuting with left translations. (b) With $\sigma_k$ as in Lemma \ref{lrandstep}, $\cP^nu(x) - u(x) = \sum_{k<n}\pgen{\nabla u \mid \lmd_x\sigma_k}$, so $|\cP^nu(x)-u(x)| \leq \sum_{k<n}\|\sigma_k\|_{\ell^q} \cdot \|\nabla u\|_{\ell^p(E_x)}$, where $E_x$ is the set of edges inside $B(x, nr_P)$. For fixed $n$ this tends to $0$ as $x \to \infty$, hence $\limsup_{x\to\infty}|u(x) - \tilde u(x)| \leq \rho^q(n)\|\nabla u\|_{\ell^p}$ for every $n$. Then $\nabla\tilde u = \nabla u - \nabla(u-\tilde u) \in c_0(E)$, and $|\cP^nu| \leq \|u\|_{\ell^\infty}$ for all $n$. (c) If $f \in \ell^p(G)$ then $|\cP^nf(x)| \leq \|P^n\|_{\ell^q}\|f\|_{\ell^p} \to 0$ by Lemma \ref{lheat}, so $\tilde f = 0$; by (a), $u \mapsto \tilde u(x)-\tilde u(y)$ is continuous on $\D^p$ and vanishes on $\ell^p(G) + \rr$. (d) By (b), $u$ tends to a constant at infinity, and such functions have trivial class \cite[Lemma 3.1]{Go15}.
\end{proof}

\subsection{The summable case}\label{s-summable}

\begin{teo}\label{tsumm}
Assume $\rho^q(0) < \infty$.
Then $\W^q_s(n) \leq 2^{-1/p} + 2\rho^q(0)$,
$\W^q_s(n)$ converges to a limit $\W^q_s(\infty)$ and
$|\W^q_s(n) - \W^q_s(\infty)| \leq 2\rho^q(n)$.
Furthermore
$\W^q_s(\infty) = \sup\{ |\tilde u(s) - \tilde u(e)| : u \in \D^p, \|\nabla u\|_{\ell^p} \leq 1\}$.
\end{teo}
\begin{proof}
By Lemma \ref{lonestep}, $|\W^q_s(m) - \W^q_s(n)| \leq 2\sum_{k=n}^{m-1}\W^q(P^k,P^{k+1}) \leq 2\rho^q(n)$ for $m \geq n$. For $n = 0$ this gives the bound, since $\W^q_s(0) \leq \|\pi_{e \to s}\|_{\ell^q} = 2^{-1/p}$. As $\rho^q(n) \to 0$, $(\W^q_s(n))_n$ is a Cauchy sequence, and letting $m \to \infty$ gives the estimate on $|\W^q_s(n) - \W^q_s(\infty)|$. Finally, by Lemma \ref{lduality}, $\W^q_s(n) = \sup\{ \cP^nu(s) - \cP^nu(e) : \|\nabla u\|_{\ell^p} \leq 1\}$, and by Lemma \ref{lbndval} each $\cP^nu(s)-\cP^nu(e)$ differs from $\tilde u(s) - \tilde u(e)$ by at most $2\rho^q(n)\|\nabla u\|_{\ell^p}$. Letting $n \to \infty$ gives the formula for $\W^q_s(\infty)$ (the set of functions is symmetric under $u \mapsto -u$).
\end{proof}

\begin{cor}\label{csumm}
Assume $\rho^q(0) < \infty$. Then $\ssl{\ell^pH}^1(G) = \{0\}$ if and only if $\W^q_s(\infty) = 0$ for every $s \in S$.
\end{cor}
\begin{proof}
If $\W^q_s(\infty) = 0$ for all $s$, then $\tilde u(s) = \tilde u(e)$ for all $u \in \D^p$ and $s \in S$; applied to $\lmd_{x^{-1}}u$ this gives $\tilde u(xs) = \tilde u(x)$, so $\tilde u$ is constant and $[u]=0$ by Lemma \ref{lbndval}(d). Conversely, if the cohomology vanishes, every $\tilde u$ is constant by Lemma \ref{lbndval}(c), so $\W^q_s(\infty) = 0$.
\end{proof}

\begin{proof}[Proof of Theorem \ref{tC}]
By Lemma \ref{lheat}(c), $\rho^q(0)<\infty$; (a) is Theorem \ref{tsumm}, (b) is Corollary \ref{csumm}, and (c) is Lemma \ref{lbndval} with Theorem \ref{tsumm}. (For virtually nilpotent groups of growth degree $d \leq 2p$, see Remark \ref{rvn}.)
\end{proof}

The patterns themselves actually converge. Let $\varphi_s : \mb{K}_p \to \rr$, $\varphi_s(\nabla u) := \tilde u(s) - \tilde u(e)$; it is well defined and continuous by Lemma \ref{lbndval}(a), it vanishes on $\mb{k}_p$ by Lemma \ref{lbndval}(c), and its norm is $\W^q_s(\infty)$.
\begin{prop}\label{plimpat}
Assume $\rho^q(0) < \infty$ and let $s \in S$. There is a unique $\tau^s_\infty \in \ell^q(E)$ with $\|\tau^s_\infty\|_{\ell^q} \leq \W^q_s(\infty)$ and $\pgen{\nabla u \mid \tau^s_\infty}_E = \tilde u(s) - \tilde u(e)$ for all $u \in \D^p$. It belongs to $\mb{F}_q$, and
\[
\|\tau^s_\infty\|_{\ell^q(E)} = \W^q_s(\infty) = \mr{dist}_{\ell^q(E)}(\tau^s_\infty, \mb{f}_q);
\]
its class in $\mb{F}_q/\mb{f}_q = (\mb{K}_p/\mb{k}_p)^*$ is $\varphi_s$. Every sequence of patterns $\tau_n$ from $P^n$ to $\lmd_sP^n$ with $\|\tau_n\|_{\ell^q} - \W^q_s(n) \to 0$ converges to $\tau^s_\infty$ in $\ell^q(E)$. In particular, $\ssl{\ell^pH}^1(G) = \{0\}$ if and only if $\tau^s_\infty = 0$ for all $s \in S$.
\end{prop}
\begin{proof}
Let $\tau_n$ be as in the statement. They are bounded; let $\tau'$ be a weak limit of a subsequence $\tau_{n_k}$. For $u \in \D^p$, $\pgen{\nabla u \mid \tau'} = \lim_k \pgen{u \mid \lmd_sP^{n_k}-P^{n_k}} = \lim_k (\cP^{n_k}u(s) - \cP^{n_k}u(e)) = \tilde u(s) - \tilde u(e)$, and $\|\tau'\|_{\ell^q} \leq \liminf_k \|\tau_{n_k}\|_{\ell^q} = \W^q_s(\infty)$ by Theorem \ref{tsumm}. Now let $\tau$ be any element of $\ell^q(E)$ with these two properties. It represents $\varphi_s$, so by the Hahn--Banach theorem and Lemma \ref{lannih}, $\W^q_s(\infty) = \|\varphi_s\| = \mr{dist}(\tau, \mb{K}_p^\perp) = \mr{dist}(\tau,\mb{f}_q) \leq \|\tau\|_{\ell^q} \leq \W^q_s(\infty)$. Thus $\tau$ is an element of least norm of the coset $\tau + \mb{f}_q$, and two such $\tau$ lie in the same coset (their difference is in $\mb{K}_p^\perp = \mb{f}_q$); by strict convexity of $\ell^q$ they coincide. Hence the whole sequence converges weakly to $\tau^s_\infty := \tau'$, and since $\|\tau_n\|_{\ell^q} \to \W^q_s(\infty) = \|\tau^s_\infty\|_{\ell^q}$, it converges in norm (uniform convexity). Moreover $\nabla^*\tau^s_\infty(x) = \lim_n (\lmd_sP^n(x) - P^n(x)) = 0$ by Lemma \ref{lheat}(b). The last claim is Corollary \ref{csumm}.
\end{proof}

\begin{rmk}\label{rlength}
The same arguments apply to $\W^q_g(n) := \W^q(P^n,\lmd_gP^n)$ for any $g \in G$: its limit $\W^q_g(\infty)$ exists and is the supremum of $|\tilde u(g) - \tilde u(e)|$ over the $u \in \D^p$ with $\|\nabla u\|_{\ell^p} \leq 1$, and $g \mapsto \W^q_g(\infty)$ is symmetric and subadditive, since by Lemma \ref{lprop}(a)
\[
\W^q(P^n,\lmd_{gh}P^n) \leq \W^q(P^n,\lmd_gP^n) + \W^q(\lmd_gP^n,\lmd_g\lmd_hP^n) = \W^q_g(n) + \W^q_h(n).
\]
Hence $\{g : \W^q_g(\infty) = 0\}$ is a subgroup. In particular, in Theorem \ref{tC}(b) any generating set may be used, and the condition does not depend on $P$, although the values $\W^q_s(\infty)$ do. As in the proof of Corollary \ref{csumm}, $\W^q_g(\infty) = 0$ if and only if $\tilde u(xg) = \tilde u(x)$ for all $x \in G$ and $u \in \D^p$. This subgroup $K$ is almost-malnormal, \ie $K \cap hKh^{-1}$ is finite for every $h \notin K$ (finite subgroups and $G$ itself are almost-malnormal). Indeed, let $h \in G$ be such that $K \cap hKh^{-1}$ is infinite, and let $u \in \D^p$ and $x \in G$. For $k = hk'h^{-1}$ with $k,k' \in K$, one has $\tilde u(xkh) = \tilde u(xhk') = \tilde u(xh)$ and $\tilde u(xk) = \tilde u(x)$, so $\tilde u(xh) - \tilde u(x) = \tilde u(xkh) - \tilde u(xk)$. The right-hand side is a sum of at most $|h|$ values of $\nabla\tilde u$, on a path from $xk$ to $xkh$, so it tends to $0$ as $k \to \infty$ in $K \cap hKh^{-1}$, since $\nabla\tilde u \in c_0(E)$ (Lemma \ref{lbndval}(b)). Hence $h \in K$. This is the analogue for boundary values of \cite[Lemma 2.11]{Go18}, by which the kernel of a cocycle with values in a representation with finite stabilisers is finite, equal to $G$, or almost-malnormal.
\end{rmk}

\subsection{\texorpdfstring{$\ell^2$}{l2}-Betti numbers}\label{s-p2}

This subsection focuses on $p=2$, and many results here are well known. The main goal is to show that the $\W^2_s(\infty)^2$, $s \in S$, sum up to the first $\ell^2$-Betti number.

Let $\HD^2 := \{h \in \D^2 : \nabla^*\nabla h = 0\}$ (harmonic functions for the simple random walk with gradient in $\ell^2$), and for $\nu$ finitely supported with zero sum let
\begin{align*}
\W^2_0(\nu) &:= \sup\{\pgen{f\mid\nu} : f \in \ell^0(G),\ \|\nabla f\|_{\ell^2(E)} \leq 1\}, \\
H(\nu) &:= \sup\{\pgen{h \mid \nu} : h \in \HD^2,\ \|\nabla h\|_{\ell^2(E)} \leq 1\}.
\end{align*}
(By Proposition \ref{plpcohom}(a), this is the cost $\W^2_0$ of \S{}\ref{s-lptransp}.)

\begin{lem}\label{lsplit}
$\W^2(\nu)^2 = \W^2_0(\nu)^2 + H(\nu)^2$.
\end{lem}
\begin{proof}
$\mb{K}_2$ is a closed subspace of $\ell^2(E)$ and $\mb{K}_2 = \mb{k}_2 \oplus \nabla\HD^2$ orthogonally, since $\nabla u \perp \mb{k}_2$ if and only if $\pgen{\nabla u \mid \nabla\delta_x} = \nabla^*\nabla u(x) = 0$ for all $x$. By Lemma \ref{lduality}, $\W^2(\nu)$ is the norm of $\Phi : \mb{K}_2 \to \rr$, $\nabla u \mapsto \pgen{u \mid \nu}$, and the norms of its restrictions to $\mb{k}_2$ and to $\nabla\HD^2$ are $\W^2_0(\nu)$ and $H(\nu)$.
\end{proof}

\begin{lem}\label{lspectral}
Let $P$ be the simple random walk. For $\nu$ finitely supported with zero sum,
\[
\W^2_0(\nu)^2 = \frac{1}{2|S|}\sum_{k\geq 0}\pgen{\cP^{2k}(\Id+\cP)\nu \mid \nu} \in [0,\infty],
\]
a series of non-negative terms.
\end{lem}
\begin{proof}
For $f \in \ell^0(G)$, $\|\nabla f\|^2_{\ell^2} = 2|S|\pgen{(\Id-\cP)f\mid f}$, and by density the supremum defining $\W^2_0$ may be taken over $\ell^2(G)$. Let $E_\nu$ be the spectral measure of the self-adjoint operator $\cP$ at $\nu$, a measure on $[-1,1]$. By the spectral theorem and the Cauchy--Schwarz inequality, $\W^2_0(\nu)^2 = \frac{1}{2|S|}\int (1-t)^{-1}\,\dd E_\nu(t)$; here $E_\nu(\{-1,1\}) = \lim_k\pgen{\cP^{2k}\nu \mid \nu} = 0$, since $\nu$ is finitely supported and $\max_xP^{2k}(x) \to 0$ (Lemma \ref{lheat}(b)). For $t \in {]-1,1[}$ the partial sums $\sum_{k \leq K} t^{2k}(1+t) = (1-t^{2K+2})/(1-t)$ increase to $(1-t)^{-1}$, so monotone convergence gives the formula, and $\pgen{\cP^{2k}(\Id+\cP)\nu\mid\nu} = \pgen{(\Id+\cP)\cP^k\nu\mid\cP^k\nu} \geq 0$.
\end{proof}

\begin{prop}\label{presist}
Let $P$ be the simple random walk and $p=q=2$. For $s\in S$ let $\eta(s) := H(\delta_s - \delta_e) = \sup\{ h(s) - h(e) : h \in \HD^2, \|\nabla h\|_{\ell^2(E)} \leq 1\}$. Then, for every $n \geq 0$,
\[
\W^2_s(n)^2 = \eta(s)^2 + \frac{1}{|S|}\sum_{k \geq n} \Big( P^{2k}(e) + P^{2k+1}(e) - P^{2k}(s) - P^{2k+1}(s) \Big),
\]
where every term of the series is non-negative, and $\sum_{s \in S} \eta(s)^2 = \beta^{(2)}_1(G)$. Consequently
\[
\sum_{s \in S} \W^2_s(n)^2 = \beta^{(2)}_1(G) + P^{2n}(e),
\]
$n \mapsto \W^2_s(n)$ is non-increasing, $\eta(s)^2 \leq \W^2_s(n)^2 \leq \eta(s)^2 + P^{2n}(e)$ and $\W^2_s(\infty) = \eta(s)$. If $G$ is amenable, $\sum_s \W^2_s(n)^2 = P^{2n}(e) = \|P^n\|_{\ell^2(G)}^2$.
\end{prop}
\begin{proof}
Let $\nu_n := \lmd_sP^n - P^n = (\delta_s-\delta_e)*P^n$. Since $\cP$ is right convolution by the symmetric measure $P$, $\pgen{\cP^j\nu_n \mid \nu_n} = \pgen{(\delta_s-\delta_e)*P^{2n+j} \mid \delta_s - \delta_e} = 2\big(P^{2n+j}(e) - P^{2n+j}(s)\big)$. Lemma \ref{lspectral} gives $\W^2_0(\nu_n)^2 = \frac{1}{|S|}\sum_{k \geq n}a_k(s)$ with $a_k(s) := P^{2k}(e)+P^{2k+1}(e)-P^{2k}(s)-P^{2k+1}(s) \geq 0$. For $h \in \HD^2$, $\pgen{h\mid\nu_n} = \cP^nh(s) - \cP^nh(e) = h(s)-h(e)$, so $H(\nu_n) = \eta(s)$, and Lemma \ref{lsplit} gives the formula for $\W^2_s(n)^2$.

Since $\sum_{s \in S}P^j(s) = |S|P^{j+1}(e)$, one gets $\sum_s a_k(s) = |S|(P^{2k}(e) - P^{2k+2}(e))$, and the sum over $s$ of the series telescopes to $P^{2n}(e)$ (recall $P^{2k}(e)\to 0$). For the harmonic part, let $\mc{H} := \nabla\HD^2 \subseteq \ell^2(E)$, a closed subspace invariant under left translations. The space of all square-summable functions on oriented edges is $\ell^2(G) \otimes \ell^2(S)$, via $\delta_{(x,xs)} \mapsto \delta_x \otimes \delta_s$, and $\mc{H}$ is a closed invariant subspace of it, so that its von Neumann dimension is $\sum_{s}\pgen{\Pi\delta_{(e,s)} \mid \delta_{(e,s)}} = \sum_s\|\Pi\delta_{(e,s)}\|^2$, where $\Pi$ is the orthogonal projection onto $\mc{H}$. As $\mc{H}$ consists of anti-symmetric functions, $\Pi\delta_{(e,s)} = \Pi\pi_{e \to s}$ with $\pi_{e\to s} = \frac12(\delta_{(e,s)} - \delta_{(s,e)})$, and $\|\Pi\pi_{e\to s}\| = \sup\{\pgen{\nabla h \mid \pi_{e\to s}} : h \in \HD^2, \|\nabla h\| \leq 1\} = \eta(s)$. Finally $\dim_G\mc{H} = \beta^{(2)}_1(G)$: the reduced cohomology $\ssl{H}^1(G,\ell^2(G))$ is identified with $\HD^2/\rr$, hence with $\mc{H}$, by Bekka \& Valette \cite{BV}, and its dimension is $\beta^{(2)}_1(G)$ (see L\"uck \cite{Luck}, and Lyons \& Peres \cite{LP16} for this normalisation).

The remaining claims follow: the series is a tail of a series of non-negative terms, each $\frac{1}{|S|}\sum_{k \geq n}a_k(s)$ is at most the sum over $s$, which is $P^{2n}(e) \to 0$, and $\beta^{(2)}_1(G) = 0$ for amenable $G$ by Cheeger \& Gromov \cite{CG}.
\end{proof}
In particular, if $G$ is amenable, then $\W^2_s(n) \to 0$, hence $\W^q_s(n) \to 0$ for every $q \geq 2$ by Lemma \ref{lprop}(b); with Theorem \ref{tC} and Remark \ref{rvn}, this recovers the vanishing of $\lph(G)$ for amenable $G$ and $p \leq 2$ \cite{Go15}.

\begin{rmk}\label{rresist}
With unit conductances, $\W^2(\delta_e,\delta_g)^2 = \tfrac12R^F(e,g)$ and $\W^2_0(\delta_e,\delta_g)^2 = \tfrac12R^W(e,g)$, where $R^F$ and $R^W$ are the free and wired effective resistances (the factor $\frac12$ comes from counting both orientations of an edge; see Lyons \& Peres \cite{LP16} for free and wired currents). Since $H(\nu)$ only depends on $\nu$ through $\pgen{h\mid\nu}$ for harmonic $h$, Lemma \ref{lsplit} and the proof above give, for every $g \in G$,
\[
\lim_n \W^2(P^n,\lmd_gP^n)^2 = \tfrac12\big(R^F(e,g) - R^W(e,g)\big),
\]
and the identity $\sum_s\eta(s)^2 = \beta^{(2)}_1(G)$ used in Proposition \ref{presist} is equivalent to $\sum_{s\in S}(R^F - R^W)(e,s) = 2\beta^{(2)}_1(G)$, \ie to the formula for the difference of the expected degrees of the free and wired uniform spanning forests \cite{LP16}.
\end{rmk}

\subsection{Further remarks}\label{s-rmk}

\begin{rmk}[Virtually nilpotent groups]\label{rvn}
Theorem \ref{tC} does not cover virtually nilpotent groups of growth degree $d \leq 2p$, for which $\rho^q(0)$ may be infinite. Their reduced $\ell^p$-cohomology vanishes for all $p$, since they have an infinite FC-centre (Kappos \cite[Theorem 6.4]{Kap}, \cite[Theorem 3.2]{Go-trans}). The transport costs also tend to $0$ directly: if $G$ is virtually nilpotent of growth degree $d \geq 1$, there is $C$ such that $\W^q_s(n) \leq C(1+n)^{-d/(2p)}$ for all $s \in S$ and $n \geq 0$. This follows from the Gaussian upper bounds of Hebisch \& Saloff-Coste on the convolution powers of $P*P$ and on their discrete gradients \cite[Theorem 5.1]{HSC}, and from the Poincar\'e inequality $\sum_{x \in B_r}|u(x) - u_r|^p \leq \frac{|B_{2r}|}{|B_r|}(2r)^p\|\nabla u\|_{\ell^p(E)}^p$, where $u_r$ is the mean of $u$ on $B_r$, applied to the balls of radius $2^k\sqrt n$, $k \geq 0$, together with Lemma \ref{lduality}. So the conclusion of Theorem \ref{tC}(b) holds for every infinite finitely generated group: $\lph(G) = \{0\}$ if and only if $\W^q_s(n) \to 0$ for every $s \in S$. For $d > 2p$, this rate is better than the bound $\W^q_s(n) \leq 2\rho^q(n) \leq Cn^{1-d/(2p)}$ which Theorem \ref{tsumm} and Lemmas \ref{lrandstep}, \ref{lheat} give when $\W^q_s(\infty) = 0$.
\end{rmk}

\begin{rmk}[Exit measures]\label{rexit}
Theorem \ref{tC} remains true with $P^n$ and $\lmd_sP^n$ replaced by the exit distributions of large finite sets. Assume that $G$ is not virtually nilpotent, or virtually nilpotent of growth degree $d > 2p$, so that $\rho^q(0) < \infty$ and $\sum_n\|P^n\|_{\ell^q(G)} < \infty$ (Lemma \ref{lheat}). For a finite set $U \subset G$ and $x \in G$, let $\ex^U_x$ be the law of $xX_T$, where $T := \inf\{n \geq 0 : xX_n \notin U\}$ is almost surely finite (Lemma \ref{lheat}(b)). Since $\tilde u$ is $P$-harmonic and the walk stays in a finite set up to time $T$, optional stopping gives $\sum_y\ex^U_x(y)\tilde u(y) = \tilde u(x)$ for $u \in \D^p$. If $U_n \subset G$ are finite and $d(e, G \setminus U_n) \to \infty$ (\eg balls, or F{\o}lner sets translated so that $e$ is deep inside), then $\W^q(\ex^{U_n}_e,\ex^{U_n}_s) \to \W^q_s(\infty)$ for $s \in S$, so that $\lph(G) = \{0\}$ if and only if these costs tend to $0$.

Indeed, for a finitely supported probability measure $\mu$, the random-step patterns of Lemma \ref{lrandstep} give $\tau_\mu := \sum_{n\geq0}\sum_y\mu(y)\lmd_y\sigma_n$, a pattern from $\mu$ to infinity with $\|\tau_\mu\|_{\ell^q} \leq L_P\,\omega(\mu)$, where $\omega(\mu) := \sum_{n\geq0}\|\mu*P^n\|_{\ell^q}$, and $\pgen{\nabla u \mid \tau_\mu} = \sum_y\mu(y)\tilde u(y) - \pgen{u\mid\mu}$ for $u \in \D^p$. Hence, if $\mu'$ is another finitely supported probability measure and $u \in \D^p$ with $\|\nabla u\|_{\ell^p} \leq 1$, then $\pgen{u \mid \mu'-\mu}$ differs from $\sum_y(\mu'(y)-\mu(y))\tilde u(y)$ by at most $\|\tau_\mu\|_{\ell^q} + \|\tau_{\mu'}\|_{\ell^q}$, and Lemma \ref{lduality} gives $|\W^q(\mu,\mu') - V(\mu,\mu')| \leq L_P(\omega(\mu)+\omega(\mu'))$, where $V(\mu,\mu') := \sup\{\sum_y(\mu'(y)-\mu(y))\tilde u(y) : u \in \D^p,\ \|\nabla u\|_{\ell^p}\leq1\}$. By optional stopping and Theorem \ref{tsumm}, $V(\ex^U_e,\ex^U_s) = \W^q_s(\infty)$. Finally $\omega(\ex^U_x) \to 0$ as $d(x,G\setminus U) \to \infty$, by dominated convergence, since $\|\mu*P^n\|_{\ell^q} \leq \min(\|\mu\|_{\ell^\infty}^{1/p},\|P^n\|_{\ell^q})$ and $\ex^U_x(y) \leq \sum_{k\geq r}P^{2\lfloor k/2\rfloor}(e)$ for $y \notin U$, where $r := \lceil d(x,G\setminus U)/r_P\rceil$ (Lemma \ref{lheat}(a)).

Bounded patterns between exit measures, made of random steps, are used in the same way in \cite[Lemmas 4.3, 4.4 and Theorem 4.5]{Go22}. If $G$ has exponential growth, then $P^{2k}(e) \leq Ce^{-ck^{1/3}}$ by Woess \cite[(14.5) Corollary (b)]{Woe}, and for balls $U_n = B_n$ the error is $O(e^{-c'n^{1/3}})$, of the same order as the bound $2\rho^q(n)$ on $|\W^q_s(n) - \W^q_s(\infty)|$: the exit measures of the balls of radius $n$ behave like $P^n$, not like $P^{n^2}$.
\end{rmk}

\begin{rmk}[Boundedness and pointwise convergence]\label{rbounded}
If $\rho^q(0) < \infty$, then $\W^q_s(n)$ is bounded (Theorem \ref{tsumm}), so boundedness carries no information. For instance, if $G$ has infinitely many ends (\eg $G$ is a non-abelian free group), then $\lph(G) \neq \{0\}$: there is a finite set $F$ such that $G \setminus F$ is the union of two disjoint infinite sets $C$ and $C'$, each a union of components of $\Gm \setminus F$; then $u := \un_C$ has finitely supported gradient, $\tilde u$ is close to $1$ far out in $C$ and close to $0$ far out in $C'$ by Lemma \ref{lbndval}(b), and $[u] \neq 0$ by Lemma \ref{lbndval}(c).

The right substitute is ``bounded, with patterns tending pointwise to $0$'': if $\rho^q(0) < \infty$, then $\lph(G) = \{0\}$ if and only if, for every $s \in S$, there are transport patterns $\tau_n$ from $P^n$ to $\lmd_sP^n$ such that $\sup_n\|\tau_n\|_{\ell^q(E)}<\infty$ and $\tau_n \to 0$ pointwise on $E$. Indeed, if the cohomology vanishes, patterns with $\|\tau_n\|_{\ell^q} \leq \W^q_s(n) + \frac1n$ tend to $0$ in norm (Theorem \ref{tsumm} and Corollary \ref{csumm}). Conversely, a bounded sequence in $\ell^q(E)$ which tends to $0$ pointwise tends to $0$ weakly, so $\tilde u(s) - \tilde u(e) = \lim_n\pgen{\nabla u \mid \tau_n} = 0$ for every $u \in \D^p$, and Corollary \ref{csumm} applies. This is the argument of \cite[Lemma 3.1]{Go-trans}, and of \cite[Lemma 4.3 and Theorem 4.5]{Go22}, where it is used for exit measures.

For $q = 1$, bounded $\ell^1$-transport costs between $\lmd_xP^n$ and $\lmd_yP^n$ force the patterns to tend pointwise to $0$, since otherwise some fixed mass would cross a fixed edge and then travel an unbounded distance; hence harmonic functions with gradient in $c_0(E)$ take the same value at $x$ and $y$ \cite[Lemma 4.9]{Go22}. For $q>1$ this mechanism disappears: the cost of moving a fixed mass over a large distance can be made small by spreading it. On a non-abelian free group, the optimal patterns converge in $\ell^q(E)$ to the flows $\tau^s_\infty$ of Proposition \ref{plimpat}, which are not all zero. This is why ``bounded'' has to be replaced by ``tends to $0$'', or by ``bounded and pointwise null''.
\end{rmk}

\begin{rmk}[Transport cost and transport amenability]\label{rtc}
Let $\eps_s(n) := \frac12\|\lmd_sP^n-P^n\|_{\ell^1}$, let $\TC_s(n) := \TC(\lmd_sP^n-P^n)$ be the $\ell^1$-transport cost of \S{}\ref{s-lptransp} (see \cite[\S{}2]{Go-err}) and, if $\eps_s(n) > 0$, let $m_s(n) := \TC_s(n)/\eps_s(n)$, the mean distance travelled by the mass which has to be moved. Lemma \ref{lprop}(c) reads
\[
\W^q_s(n) \leq \TC_s(n)^{1/q}\big(\tfrac12\eps_s(n)\big)^{1/p} = 2^{-1/p}m_s(n)^{1/q}\eps_s(n).
\]
If the $P^n$ can be used in the definition of transport amenability \cite[Definition 2.5]{Go-err}, \ie if $\eps_s(n) \to 0$ and $\sup_n\TC_s(n) < \infty$ for every $s \in S$, then $\W^q_s(n) \to 0$ for every $q>1$, so Theorem \ref{tC} recovers \cite[Theorem 1.3]{Go-trans} for such walks when $\rho^q(0)<\infty$. On the other hand, if $G$ does not have property (T), then $\max_s\TC_s(n) \geq 1$ for every $n$. Indeed, there is then a non-zero $P$-harmonic cocycle $b$ with values in a unitary representation, by a theorem of Shalom \cite[Theorem 0.2]{Sha00} and \cite[Corollary 3.2]{Go18}. For a unit vector $v$, the function $h(g) := \pgen{b(g) \mid v}$ is $P$-harmonic \cite[Lemma 3.3]{Go18}, $\|\nabla h\|_{\ell^\infty(E)} \leq \max_{t \in S}\|b(t)\|$ and $\pgen{h \mid \lmd_sP^n - P^n} = h(s) - h(e) = \pgen{b(s) \mid v}$, so Lemma \ref{lduality} (with $q=1$) gives $\|b(s)\| \leq \TC_s(n)\max_{t \in S}\|b(t)\|$. So the $\ell^1$-cost never tends to $0$, and the $\ell^q$-cost can only do so because the mass to be moved, $\eps_s(n)$, tends to $0$ and can be spread over many edges.
\end{rmk}

\begin{rmk}[The usual Wasserstein distances]\label{rwass}
The usual $q$-Wasserstein distance (cost $d_\Gm^q$) is at least $\TC$, so by the previous remark it never tends to $0$ on groups without (T). Nor is its boundedness equivalent to the vanishing: on $(\zz/2\zz)\wr\zz^2$ with a lazy $P$, $\eps_s(n) \to 0$ since the walk is Liouville (Kaimanovich \& Vershik \cite{KV}), so $\sup_n\max_s\TC_s(n) = \infty$, as otherwise the $P^n$ could be used in the definition of transport amenability, which fails for this group \cite[Theorem A]{Go-err}; yet its reduced $\ell^p$-cohomology vanishes for all $p$ \cite[Theorem 1.2 and Corollary 3.14]{Go15}. So the relevant notion for the question is the $\ell^q$-norm of patterns, a discrete negative Sobolev norm, and not a Wasserstein distance (see also the comparison after the definition of $\W^q$ in \S{}\ref{s-lptransp}).
\end{rmk}

\begin{rmk}[Liouville groups]\label{rliou}
If $(G,P)$ is Liouville and $\rho^q(0)<\infty$, then $\W^q_s(n) \to 0$ for all $1<q<\infty$. Indeed, by Remark \ref{relem}(2) and Lemma \ref{lbndval}(a), the supremum giving $\W^q_s(\infty)$ in Theorem \ref{tsumm} may be taken over bounded $u$, for which $\tilde u$ is a bounded $P$-harmonic function, hence constant. This is \cite[Theorem 1.2 and Corollary 3.14]{Go15} in the present language. Together with Remark \ref{rwass}: on $(\zz/2\zz)\wr\zz^2$, $\W^q_s(n) \to 0$ for every $q>1$ although $\TC_s(n)$ is unbounded, so the $\ell^q$-optimal patterns are very far from the $\ell^1$-optimal ones and the interpolation of Remark \ref{rtc} is far from sharp.
\end{rmk}

\begin{rmk}[Asymptotic stabilisers of the Poisson boundary]\label{rasstab}
The Liouville property can be weakened to an asymptotic invariance of the harmonic measure. Let $(\del,\nu)$ be the Poisson boundary of $(G,P)$, with its harmonic measure $\nu$ (see Kaimanovich \& Vershik \cite{KV}), so that the bounded $P$-harmonic functions are the $h(g) = \int\hat h\,\dd(g_*\nu)$ with $\hat h \in L^\infty(\del,\nu)$, and $\|h\|_\infty = \|\hat h\|_\infty$. Call a sequence $(g_j)$ leaving every finite subset of $G$ an \emph{asymptotic stabiliser} of the Poisson boundary if $\|(x^{-1}g_jx)_*\nu - \nu\|_{\mr{TV}} \to 0$ for every $x \in G$. Since $(g_jx)_*\nu - x_*\nu = x_*\big((x^{-1}g_jx)_*\nu - \nu\big)$, this means that $|h(g_jx) - h(x)| \to 0$ for every $x$, uniformly over the bounded $P$-harmonic $h$ with $\|h\|_\infty \leq 1$.

If the Poisson boundary has an asymptotic stabiliser, then $\lph(G) = \{0\}$ for all $1<p<\infty$. By Lemma \ref{lheat}(c) and Remark \ref{rvn}, we may assume that $\rho^q(0)<\infty$. Let $u \in \D^p$ be bounded. By Lemma \ref{lbndval}(a),(b), $\tilde u$ is a bounded $P$-harmonic function with $\nabla\tilde u \in c_0(E)$, and for $x \in G$ and $s \in S$
\[
\tilde u(xs) - \tilde u(x) = \big(\tilde u(g_jxs) - \tilde u(g_jx)\big) + \big(\tilde u(xs) - \tilde u(g_jxs)\big) + \big(\tilde u(g_jx) - \tilde u(x)\big),
\]
where the first bracket, $\nabla\tilde u(g_jx,g_jxs)$, tends to $0$ because $g_jx \to \infty$, and the other two by assumption. So $\tilde u$ is constant; by Remark \ref{relem}(2) and Lemma \ref{lbndval}(a) this holds for every $u \in \D^p$, and Lemma \ref{lbndval}(d) concludes. If $(G,P)$ is Liouville, every sequence leaving the finite subsets of $G$ is an asymptotic stabiliser. So is every sequence of distinct elements of an infinite normal subgroup of $G$ contained in the stabiliser $\{g : g_*\nu = \nu\}$ of the harmonic measure.

This asymptotic criterion does not apply to many groups where $\lph(G) = \{0\}$ for all $1<p<\infty$ (\eg consider $C_2 \wr \zz^3$).
\end{rmk}

\end{document}